\documentclass{interact}

\usepackage{mathtools,mathrsfs}
\usepackage{enumitem}
\usepackage{xcolor}
\usepackage{needspace,etoolbox}
\makeatletter
\newcommand{\keepwithnext}{\Needspace*{5\baselineskip}}
\makeatother
\usepackage[colorlinks=true,linkcolor=blue!60!black,citecolor=blue!60!black,urlcolor=blue!60!black]{hyperref}

\usepackage[numbers,sort&compress]{natbib}
\makeatletter
\def\NAT@def@citea{\def\@citea{\NAT@separator}}
\makeatother
\bibpunct[, ]{[}{]}{,}{n}{,}{,}

\makeatletter
\newtheoremstyle{thmstyleone}{.5\baselineskip}{.5\baselineskip}%
{\itshape}{}{\bfseries}{}{ }{\thmname{#1}\thmnumber{ #2}\thmnote{ (#3)}}%
\newtheoremstyle{thmstyletwo}{.5\baselineskip}{.5\baselineskip}%
{}{}{\bfseries}{}{ }{\thmname{#1}\thmnumber{ #2}\thmnote{ (#3)}}%
\newtheoremstyle{thmstylethree}{.5\baselineskip}{.5\baselineskip}%
{}{}{\bfseries}{}{ }{\thmname{#1}\thmnumber{ #2}\thmnote{ (#3)}}%
\makeatother
\theoremstyle{thmstyleone}
\newtheorem{theorem}{Theorem}
\newtheorem{proposition}{Proposition}
\newtheorem{lemma}{Lemma}
\newtheorem{corollary}{Corollary}
\makeatletter
\let\c@proposition\c@theorem
\let\c@lemma\c@theorem
\let\c@corollary\c@theorem
\makeatother
\theoremstyle{thmstyletwo}
\newtheorem{example}{Example}
\newtheorem{remark}{Remark}
\theoremstyle{thmstylethree}
\newtheorem{definition}{Definition}
\theoremstyle{thmstyleone}
\AtBeginDocument{%
  \BeforeBeginEnvironment{theorem}{\keepwithnext}%
  \BeforeBeginEnvironment{proposition}{\keepwithnext}%
  \BeforeBeginEnvironment{lemma}{\keepwithnext}%
  \BeforeBeginEnvironment{corollary}{\keepwithnext}%
  \BeforeBeginEnvironment{definition}{\keepwithnext}%
  \BeforeBeginEnvironment{remark}{\keepwithnext}%
  \BeforeBeginEnvironment{example}{\keepwithnext}%
  \BeforeBeginEnvironment{proof}{\keepwithnext}%
}
\newcommand{\bmhead}[1]{\medskip\noindent\textbf{#1}\par\smallskip}
\providecommand{\R}{\mathbb{R}}
\providecommand{\C}{\mathbb{C}}

\providecommand{\E}{\mathbb{E}}
\providecommand{\Prob}{\mathbb{P}}
\providecommand{\Var}{\operatorname{Var}}
\providecommand{\Cov}{\operatorname{Cov}}
\providecommand{\KL}{\operatorname{KL}}
\providecommand{\Rpos}{\mathbb{R}_{>0}}
\providecommand{\Leh}{\mathscr{L}}
\providecommand{\Mellin}{\mathcal{M}}
\providecommand{\dd}{\,\mathrm{d}}
\providecommand{\supp}{\operatorname{supp}}
\providecommand{\eqdef}{\mathrel{\vcentcolon=}}

\providecommand{\LL}{\mathrm{LL}}
\providecommand{\xv}{\mathbf{x}}
\providecommand{\st}{\mathrm{st}}
\providecommand{\lr}{\mathrm{lr}}
\providecommand{\logit}{\operatorname{logit}}

\begin{document}

\articletype{ARTICLE}

\title{On Lehmer--Mellin--Lambert Transform and Related Topics}

\author{
\name{Masoud Ataei$^{a}$ and Vladimir V. Vinogradov$^{b,c}$\thanks{CONTACT M.~Ataei. Email: masoud.ataei@utoronto.ca}}
\affil{$^{a}$Department of Mathematical and Computational Sciences,
  University of Toronto, Canada}
\affil{$^{b}$Department of Mathematics, Ohio University, USA}
\affil{$^{c}$Department of Computer and Mathematical Sciences,
  University of Toronto Scarborough, Canada}
}

\maketitle

\begin{abstract}
We introduce a new transform of a finite signal, the
Lehmer--Mellin--Lambert transform, by employing a composition of the
Lehmer and Mellin transforms with a map whose inverse is expressed
in terms of the Lambert W function. The output of this transform is a probability law on
the real line, which belongs to a new three-parameter family
which we term Lehmer--Lambert distributions. For each member of this
class, its distribution function, density and quantile
function are derived in closed form, with the quantile function expressed
in terms of the principal real branch of the Lambert W function. This
probability law is invariant under changes of gain and of a power-law calibration of
the signal. We derive its shape, tail asymptotics, moments and establish new limit theorems,
and we further investigate its applications in the analysis of
electroencephalograms, EEGs, of patients with a major depressive
disorder, which has a potential to help diagnose this disorder. Several open problems are presented.

\end{abstract}


\section{Introduction}\label{sec:intro}

This paper introduces a new transform of a positive signal and
a probability distribution built from the
signal through its Lehmer transform, the ratio of the power
sums of the signal at two consecutive orders read as a function of
the order. The power sums are identified as particular values of the Mellin transform of the
signal, so the Lehmer transform is the ratio of the Mellin transform
at two consecutive arguments. The
transform is a strictly increasing analytic curve from the smallest
observation to the largest, which is hereinafter referred to as the
Lehmer curve of the signal, and any increasing map of that range
onto the unit interval turns it into the cumulative distribution
function of a probability law. Hereinafter, a cumulative distribution
function is referred to as a distribution function. The map we use
is inverted by the Lambert $W$ function, the multivalued inverse of
$w\mapsto we^{w}$, whose principal real branch $W_0$
increases on $[-e^{-1},\infty)$ and is the only branch
that is used in this paper.

The whole construction consists of three operations applied in
a sequence, namely, the Mellin transform of the signal, the Lehmer ratio of its
values at two consecutive arguments, and a closing map whose inverse is expressed in terms
of the Lambert $W$ function. We term this composition the
Lehmer--Mellin--Lambert transform of the signal. Its output is a new
probability law on the real line, which we term the Lehmer--Lambert
distribution. This law places its probability at the orders at which the
signal changes scale. A special case of this distribution, constructed
starting from a sample, with the closing map fixed at a single value of
the parameters, goes back to Ataei and Wang~\cite{ataei2022}. This
paper presents a comprehensive theory of the Lehmer--Lambert
distribution. Here, the Lehmer--Mellin--Lambert transform is defined
on positive measures on the positive semi-axis, and the probability law is identified as a
composition of two Lehmer curves. In particular, we demonstrate that
the Lehmer--Lambert law of a prefrontal EEG channel of a patient with a
major depressive disorder may be bimodal, whereas that of a healthy
control is unimodal, which is a qualitative feature of the signal that
does not seem to have a known counterpart among the usual EEG
descriptors.

The Lambert $W$ function has
recently been generalized by Kreinin, Marchenko and
Vinogradov~\cite{kreinin2026}, who introduced a generalized Lambert
function defined by an implicit equation and proved that it is
itself the cumulative distribution function of a previously unknown
absolutely continuous random variable. The present paper is of
a similar spirit, since the distribution function
which we derive is a
composition of Lambert type. This distribution
function admits a closed form representation, its
quantile function has a closed form up to
inversion of the analytic Lehmer curve, and its density is
the product of an escort covariance of the signal and an explicit
function of the Lehmer mean of the signal. The law is the same
for a signal per se, and for any of its rescaled or
power-transformed versions, and for a sample considered, both its tails have exponential
asymptotics with rates equal
to the two extreme logarithmic gaps of the sample. The law is a
representation of a signal rather than a model fitted to it.

The Lehmer transform grew out of the so-called Lehmer means~\cite{lehmer1971},
the ratios of consecutive power sums that contain the harmonic,
arithmetic and contraharmonic means and belong to the class of Gini
means~\cite{gini1938}. The reading of the family as a single
function of its order was proposed by Ataei and
Wang~\cite{ataei2022}, who called the order the \emph{suddency moment},
composed the curve with a map of Lambert type, and used the modes
and the entropy of the resulting Lehmer--Lambert law as features which make it
possible to distinguish between patients with major depressive disorder and healthy controls.

A
comprehensive theory of the Lehmer transform is developed by
Ataei~\cite{ataei2026}, who identified the logarithm
of the transform as the unit increment of the free energy of a
family of Esscher transforms of the signal, in the sense of
risk theory~\cite{esscher1932}, which are also known as the escort
distributions of statistical mechanics~\cite{beck1993} and as the
conjugate measures of Cram\'er's theory of large deviations; the slope of the
transform is then an escort covariance and the slope of its
logarithm is recognized as a Jeffreys divergence between neighbouring members of
the family.
Lehmer aggregation has also served as a new trainable activation in
neural networks~\cite{ataei2025}.

Our construction continues a tradition of generating
new distributions by composing a distribution function with a monotone
transformation, as in the transformed-transformer families of
Alzaatreh, Lee and Famoye~\cite{alzaatreh2013} and the Lambert
families of Goerg~\cite{goerg2011}, in which the Lambert $W$
function serves to introduce skewness or heavy tails into a base random variable. The present law differs from those listed above in
the choice of the transforms which are being composed. The object is the Lehmer curve of the signal
rather than a distribution function, and the map is the second Lehmer
curve, namely, that of the product of two independent random
variables, an exponential and a lognormal ones. The inverse of
this curve is expressed in terms of the Lambert $W$ function.

The remainder of the paper is organized as follows:
Section~\ref{sec:lehmer} introduces Lehmer transform and
its inverse. Section~\ref{sec:ll} defines the
Lehmer--Mellin--Lambert transform and the Lehmer--Lambert
distribution and derives the basic properties of the
latter. Section~\ref{sec:properties} presents its shape, tail
asymptotics, moments, entropy and
relevant limit theorems. Section~\ref{sec:estimation} concerns applications to EEG
analysis, and Section~\ref{sec:conclusion} contains concluding
remarks.
Technical proofs are deferred to Appendix~\ref{app:proofs}, and
for the reader's convenience, several previously known probability
laws which appear in the paper are reviewed in
Appendix~\ref{app:laws}. However, even with the inclusion of
Appendix~\ref{app:laws}, this paper is not self-contained, and we
refer the reader to the corresponding references given throughout
the paper. For instance, we refer to Steutel and van
Harn~\cite{steutel2004} for various issues on infinite divisibility.

\section{Lehmer transform}\label{sec:lehmer}

For a finite string of $n$ positive numbers $\xv=(x_1,\dots,x_n)$,
which is hereinafter referred to as a \emph{signal}, the Lehmer
transform of $\xv$ is defined as the ratio of consecutive power sums,
i.e.,
\begin{equation}\label{eq:defdata}
  \Leh(s)=\frac{\sum_{i=1}^{n}x_i^{\,s}}{\sum_{i=1}^{n}x_i^{\,s-1}},
  \qquad s\in\R .
\end{equation}
The function $s\mapsto\Leh(s)$, as well as its graph, is referred to
as the \emph{Lehmer curve} of the signal $\xv$. The same terminology is
used below for the Lehmer transform $\Leh_\mu$ of a measure $\mu$.
This definition of a signal is formal, but it is motivated by
numerous applications, in which a signal is a record of positive
measurements, such as the amplitudes of a recording taken in temporal
order. The transform disregards the order of specific entries, so that
only the multiset of the values matters, and repeated values enter
with their multiplicities.

We interpret $x^{s}=e^{s\log x}$ as a Boltzmann weight $e^{-s\mathcal E}$ with
energy $\mathcal E=-\log x$ at inverse temperature $s$, so that the transform is the ratio of a partition function at
consecutive orders, and every
property of the transform flows from such an interpretation.

Our theory is developed in the case where $\mu$ is a finite
positive Borel measure on the positive semi-axis $\Rpos=(0,+\infty)$, which covers both the empirical
measure $\sum_i\delta_{x_i}$ of a signal, where $\delta_x$
denotes the unit point mass (also termed a point source) at $x$, and an absolutely
continuous probability distribution on $\Rpos$. No restriction is
imposed on the Lebesgue decomposition of $\mu$, which may also
possess a singular continuous component.

In the sequel, a
measure is positive by default, and signed measures are not a
topic of this paper. Throughout, $X$ denotes the identity
map $x\mapsto x$ on $\Rpos$, which is treated as a random variable
under the probability measures introduced below, and
$\log$ denotes the natural logarithm.

For a random variable $Y$
and a probability law $F$, we write $Y\sim F$ if $Y$ has the law $F$,
and for two random variables $Y$ and $Y'$, we write $Y\overset{d}{=}Y'$
if they have the same law. In particular, $Y\sim\mathrm{Uniform}(a,b)$
means that $Y$ is uniformly distributed on the interval $(a,b)$.
Also, $Y_n\xrightarrow{d}Y$ and $Y_n\xrightarrow{\Prob}Y$ mean
that the sequence of random variables $Y_n$ converges to $Y$ in law and in
probability, respectively, whereas $\mu_n\Rightarrow\mu$ denotes the
weak convergence of finite measures on $\Rpos$, i.e., $\int
f\dd\mu_n\to\int f\dd\mu$ for every bounded continuous function $f$.

\begin{definition}[Transform and escorts]\label{def:Z}
  The \emph{partition function} and the \emph{free energy} of $\mu$
  are defined as
  \begin{equation*}
    Z_\mu(s)\eqdef\int_{\Rpos}x^{s}\dd\mu(x)
    \quad\text{and}\quad
    K_\mu\eqdef\log Z_\mu ,
  \end{equation*}
  respectively.
  The \emph{Lehmer transform} of $\mu$ and its logarithm are defined by
  \begin{equation*}
    \Leh_\mu(s)\eqdef\frac{Z_\mu(s)}{Z_\mu(s-1)}
    \quad\text{and}\quad
    \Lambda_\mu\eqdef\log\Leh_\mu ,
  \end{equation*}
  respectively.
  For every $u$ for which $Z_\mu(u)<\infty$, the \emph{escort measure} of
  order $u$ is defined as the following probability measure:
  \begin{equation*}
    \dd\mu_u\eqdef\frac{x^{u}\dd\mu(x)}{Z_\mu(u)} .
  \end{equation*}
  For a signal, the escort weights are $p_i(u)=x_i^{u}/\sum_jx_j^{u}$.
\end{definition}

One can recognize the partition function as the Mellin transform of $\mu$ up to a
shift of the argument by one, since the Mellin transform of $\mu$
at $s$ is $\int_{\Rpos}x^{s-1}\dd\mu(x)=Z_\mu(s-1)$, so the Lehmer
transform is the ratio of the Mellin transform of the signal at two
consecutive arguments, whereas its logarithm is the corresponding
increment of the logarithm of the Mellin transform. It is relevant
for us that the multiplicativity of the Mellin transform under multiplicative
convolution implies that the Mellin transform of a product of independent
factors is the product of their Mellin transforms, and
the same is true for the Lehmer transform.

The order $s$ is called the \emph{suddency moment}, a name coined
by Ataei and Wang~\cite{ataei2022}. Raising $s$ tilts the escort
toward the largest observation, whereas lowering it tilts the escort
toward the smallest, so the order controls how sharply the statistic
responds to sudden large or small excursions of the signal, and the
whole curve records the signal as a function of that sensitivity.
The escorts form a natural exponential family with natural parameter $u$,
sufficient statistic $\log X$ and log-partition function $K_\mu$.
For a compactly supported measure $\mu$, all the quantities are finite for every
real $s$. Moreover, $Z_\mu$ is entire and positive on $\R$, so that
$K_\mu$ and $\Leh_\mu$ are real-analytic, and the free energy is strictly convex unless $\mu$ is a point
mass, so that $\Leh_\mu$ is strictly increasing.

The following theorem is
of a particular value for the development of the theory.

\begin{theorem}[Basic identities]\label{thm:master}
  Let $\mu$ have compact support in $\Rpos$ and not be a point mass,
  and let $\E_{\mu_u}$, $\Var_{\mu_u}$ and $\Cov_{\mu_u}$ denote the
  expectation, the variance and the covariance with respect to the
  escort measure $\mu_u$. Then, the following assertions hold.
  \begin{enumerate}[label=\textup{(\roman*)},leftmargin=2.2em]
  \item For all real $s$,
  \begin{equation}\label{eq:master}
    \Leh_\mu(s)=\E_{\mu_{s-1}}[X]=\exp\bigl(K_\mu(s)-K_\mu(s-1)\bigr).
  \end{equation}
  \item The derivatives of the free energy coincide with the
  corresponding escort moments, namely,
  \begin{equation}\label{eq:Kderiv}
    K_\mu'(u)=\E_{\mu_u}[\log X]
    \quad\text{and}\quad
    K_\mu''(u)=\Var_{\mu_u}(\log X).
  \end{equation}
  \item The slope of the transform is an escort covariance, namely,
  \begin{equation}\label{eq:covid}
    \Leh_\mu'(s)=\Cov_{\mu_{s-1}}\bigl(X,\log X\bigr)
    =\Leh_\mu(s)\bigl[K_\mu'(s)-K_\mu'(s-1)\bigr]>0 .
  \end{equation}
  \item The slope of its logarithm is a Jeffreys divergence, namely,
  \begin{equation}\label{eq:jeffreysslope}
    \Lambda_\mu'(s)=\int_{s-1}^{s}K_\mu''(u)\dd u=J(\mu_{s-1},\mu_s),
    \qquad
    J(P,Q)=\KL(P\|Q)+\KL(Q\|P),
  \end{equation}
  where
  \begin{equation*}
    \KL(P\|Q)=\int\log\frac{\dd P}{\dd Q}\,\dd P
  \end{equation*}
  denotes the
  Kullback--Leibler divergence of $P$ from $Q$.
  \item If $\supp\mu\subset[m,M]$ with finite values $m$ and $M$,
  then, for all $s$,
  \begin{equation}\label{eq:gruss}
    \Leh_\mu'(s)\le\tfrac14(M-m)\log(M/m).
  \end{equation}
  \end{enumerate}
\end{theorem}

We refer to Kullback and Leibler~\cite{kullback1951} and Cover and
Thomas~\cite{cover2006} for the Kullback--Leibler divergence, which
appears in assertion (iv).
The transform at order $s$ is the mean of the signal under the escort,
which is of order $s-1$, and its slope is the covariance of $X$ and
$\log X$ under the tilted signal, a measure of its dispersion.
The slope of its logarithm measures how distinguishable the tilted
ensembles at inverse temperatures $s-1$ and $s$ are, or equivalently
it is the Fisher information $I(u)=K_\mu''(u)$ of the escort family
averaged over one unit of suddency.

Given a signal, write
\begin{equation}\label{eq:powersums}
  P_u=\sum_ix_i^{u}
  \quad\text{and}\quad
  Q_u=\sum_ix_i^{u}\log x_i .
\end{equation}
Then, the Lehmer transform \eqref{eq:defdata} and
representation \eqref{eq:covid} for the covariance can be written
down as follows:
\begin{equation}\label{eq:powersumslope}
  \Leh(s)=\frac{P_s}{P_{s-1}}
  \quad\text{and}\quad
  \Leh'(s)=\frac{P_s}{P_{s-1}}\Bigl[\frac{Q_s}{P_s}-\frac{Q_{s-1}}{P_{s-1}}\Bigr].
\end{equation}
No differentiation is needed to evaluate the slope, because
the derivative of a power sum $P_u$, which emerges in formula \eqref{eq:powersums}, with respect to the order $u$ is again a
power sum, namely, the sum $Q_u$, in which the
powers of the observations are weighted by their logarithms. Hence,
the slope $\Leh'(s)$ is a rational expression involving the following four sums: $P_s$,
$P_{s-1}$, $Q_s$ and $Q_{s-1}$.

\begin{theorem}[Shape of the curve]\label{thm:statgen}
  The following assertions hold.
  \begin{enumerate}[label=\textup{(\roman*)},leftmargin=2.2em]
  \item Let $\mu$ be compactly supported with
  $m=\min\supp\mu<M=\max\supp\mu$. Then, $\Leh_\mu:\R\to(m,M)$ is a
  strictly increasing real-analytic bijection onto an open interval.
  \item Suppose that $\mu$ is finitely supported, and let $w_M$ and
  $w_m$ be the masses of $M$ and $m$, respectively. Let $M'$ and $m'$ be the
  largest support point below $M$ and the smallest support point
  above $m$, with masses $w_{M'}$ and $w_{m'}$, respectively. Then, as $s\to\infty$,
  we ascertain that
  \begin{equation}\label{eq:georate}
    M-\Leh_\mu(s)\sim\frac{w_{M'}}{w_M}\,M\Bigl(1-\frac{M'}{M}\Bigr)\Bigl(\frac{M'}{M}\Bigr)^{s-1}
  \end{equation}
  and that, as $s\to-\infty$,
  \begin{equation}\label{eq:georatemin}
    \Leh_\mu(s)-m\sim\frac{w_{m'}}{w_m}\,m\Bigl(\frac{m'}{m}-1\Bigr)\Bigl(\frac{m}{m'}\Bigr)^{1-s}.
  \end{equation}
  \end{enumerate}
\end{theorem}

It is relevant that the values $\Leh_\mu(0)$, $\Leh_\mu(1)$ and $\Leh_\mu(2)$ of the
curve are the harmonic, arithmetic and contraharmonic means of
$\mu$, respectively.

\begin{remark}[Suddency map]\label{rem:suddencymap}
Since the curve $\Leh_\mu$ is a strictly increasing analytic bijection, it possesses
an analytic inverse transform, which converts a statistic back into the order
that generates it. We call it the \emph{suddency map} (see also
Ataei~\cite{ataei2026}).
\end{remark}

In this way, the suddency map reads the suddency moment directly
from the data. The following proposition establishes the analytic
properties of the suddency map, describes its local behaviour at the
arithmetic mean of the signal and provides its explicit form in the
case of a two-point measure.

\begin{proposition}[Inverse Lehmer transform]\label{prop:inverse}
  The following assertions hold.
  \begin{enumerate}[label=\textup{(\roman*)},leftmargin=2.2em]
  \item Let $\mu$ be compactly supported with
  $m=\min\supp\mu<M=\max\supp\mu$. Then, the inverse transform
  $\Leh_\mu^{-1}:(m,M)\to\R$ exists and is real-analytic, with
  \begin{equation*}
    \frac{\dd}{\dd t}\Leh_\mu^{-1}(t)
    =\frac{1}{\Cov_{\mu_{\Leh_\mu^{-1}(t)-1}}(X,\log X)} .
  \end{equation*}
  \item At the point $t=\Leh_\mu(1)$, which is the arithmetic mean of
  $\mu$ and is hereinafter referred to as the arithmetic node, the
  inverse transform admits the following expansion as
  $t\to\Leh_\mu(1)$:
  \begin{equation}\label{eq:suddencymap}
    \Leh_\mu^{-1}(t)=1+\frac{t-\Leh_\mu(1)}{\Cov_{\mu_0}(X,\log X)}
    +O\bigl((t-\Leh_\mu(1))^{2}\bigr),
  \end{equation}
  where $\mu_0=\mu/\mu(\Rpos)$.
  \item In the case of a two-point measure $\mu$ comprised of two atoms $m<M$ with masses
  $w_m$ and $w_M$, the inverse transform becomes a logit, namely,
  \begin{equation}\label{eq:twopointinverse}
    \Leh_\mu^{-1}(t)=1+\frac{1}{\log(M/m)}\log\frac{w_m(t-m)}{w_M(M-t)},
    \qquad m<t<M .
  \end{equation}
  \end{enumerate}
\end{proposition}

\begin{proof}\leavevmode

  \noindent(i) By Theorem~\ref{thm:master}, the derivative of $\Leh_\mu$ is
  positive, and by Theorem~\ref{thm:statgen}(i), the curve is a
  real-analytic bijection onto $(m,M)$. Subsequently, the analytic inverse function
  theorem gives a real-analytic inverse, and the derivative of the
  inverse is the reciprocal of the covariance \eqref{eq:covid}.

  \noindent(ii) The expansion
  \eqref{eq:suddencymap} is the first-order Taylor expansion of the
  inverse, i.e., it provides the leading Lagrange--B\"urmann coefficient
  at $t_0=\Leh_\mu(1)$ (see, e.g., Whittaker and
  Watson~\cite{whittaker1927} or
  Abramowitz and Stegun~\cite{abramowitz1964} for the
  Lagrange--B\"urmann formula), where the escort of order $0$ is the
  normalized measure.

  \noindent(iii) For a two-point measure $\mu=w_m\delta_m+w_M\delta_M$, one
  obtains that
  \begin{equation}\label{eq:twoatomcurve}
    \Leh_\mu(s)=\frac{w_mm^{s}+w_MM^{s}}{w_mm^{s-1}+w_MM^{s-1}},
  \end{equation}
  and solving $\Leh_\mu(s)=t$ for $s$ stipulates that
  \begin{equation*}
    \Bigl(\frac Mm\Bigr)^{s-1}=\frac{w_m(t-m)}{w_M(M-t)} ,
  \end{equation*}
  which implies the validity of formula \eqref{eq:twopointinverse} by taking
  logarithms, after some algebra.
\end{proof}

The following assertion contains some relevant calculus of the Lehmer transform.

\begin{theorem}[Calculus of Lehmer transform]\label{thm:calculus}
  Let $\mu$ be a positive measure on $\Rpos$ whose partition function is finite
  at the orders concerned. Then, the following assertions hold.
  \begin{enumerate}[label=\textup{(\roman*)},leftmargin=2.2em]
  \item The dilation $x\mapsto\lambda x$ transforms $\Leh_\mu$ into
    $\lambda\Leh_\mu$.
  \item The power map $x\mapsto x^{r}$ transforms $Z_\mu(s)$ into $Z_\mu(rs)$.
  \item Let $\mu\boxtimes\rho$ denote the image of $\mu\otimes\rho$ under
    multiplication, such that for probability laws $\mu$ and
    $\rho$, it becomes the law of the
    product of two independent random variables with laws $\mu$ and $\rho$,
    respectively.
    Then
    \begin{equation}\label{eq:character}
      Z_{\mu\boxtimes\rho}=Z_\mu Z_\rho
      \quad\text{and}\quad
      \Leh_{\mu\boxtimes\rho}=\Leh_\mu\Leh_\rho .
    \end{equation}
    Also, if $\mu$ is a probability distribution under which $\log X$ is
    infinitely divisible, the multiplicative
    convolution powers $\mu^{\boxtimes t}$, which are defined as the
    images under the exponential map of the $t$-th convolution powers
    of the law of $\log X$, exist for all $t>0$, such that
    \begin{equation}\label{eq:power}
      \Leh_{\mu^{\boxtimes t}}=\Leh_\mu^{\,t}.
    \end{equation}
  \item If $\mu$ is the exponential law with mean $\theta$, then $\Leh_\mu(s)=\theta s$ for
    $s>0$.
    If $\mu$ is the lognormal law with parameters $(m_0,\sigma^{2})$, then
    \begin{equation*}
      \Leh_\mu(s)=e^{m_0+\sigma^{2}(s-1/2)} .
    \end{equation*}
  \end{enumerate}
\end{theorem}

Recall that we refer to Steutel and van Harn~\cite{steutel2004} for
infinite divisibility, which emerges in part (iii) of
Theorem~\ref{thm:calculus}.

Two consequences of Theorem~\ref{thm:calculus} are used in the
construction of the next section. By
Theorem~\ref{thm:calculus}(i) one may fix the lower endpoint of the range of the curve at any
value, but not the upper one, since the ratio of the extremes is
determined by the signal; moving the upper endpoint requires a power
map, by Theorem~\ref{thm:calculus}(ii). Also, a power map rescales the suddency axis.
Namely, by Theorem~\ref{thm:calculus}(ii), the power map $x\mapsto x^{r}$
replaces the logarithm of the Lehmer transform
\begin{equation*}
  \Lambda_\mu(s)=K_\mu(s)-K_\mu(s-1)
  \qquad\text{by}\qquad
  K_\mu(rs)-K_\mu(rs-r),
\end{equation*}
i.e., it rescales the argument of the free energy and changes the
length of its increment from $1$ to $r$. By
Theorem~\ref{thm:calculus}(iii) and (iv), the curve of a product of an exponential and a
lognormal random variables is the product of an affine and a log-affine
curve, whose inverse is expressed in terms of the Lambert $W$ function. This is the
point at which the Lambert $W$ function enters the
construction.

\section{Lehmer--Mellin--Lambert transform}\label{sec:ll}

In this section, we introduce a new transform which turns the Lehmer curve of a signal
(see Section~\ref{sec:lehmer}) into a
probability law on the real line. In view of Theorem~\ref{thm:statgen}(i), the curve is a strictly increasing
continuous bijection of $\R$ onto $(m,M)$. Hence, any increasing
bijection of $(m,M)$ onto $(0,1)$, applied to the curve, produces a
distribution function on $\R$. The construction of such a bijection involves
two operations. The first one is a standardization of the signal,
which makes the range of the standardized Lehmer curve invariant,
namely, the open interval $(1,L_+)$ for each signal. The second one is an increasing map of
$(1,L_+)$ onto the unit interval, taken from a two-parameter family of
maps whose inverses are expressed in terms of the Lambert $W$ function.
The level $L_+$ of the standardization is chosen once and for all,
whereas the two parameters of the map are allowed to vary. Such an
approach stipulates that all the laws of the resulting family are supported by $\R$,
irrespective of the particular values of the parameters.

The composition of the Mellin transform
of the standardized signal, the Lehmer ratio of its values and the
closing map, whose inverse is expressed in terms of the Lambert $W$ function, is the
Lehmer--Mellin--Lambert transform, whereas its
output is the Lehmer--Lambert distribution.

\begin{definition}[Standardization]\label{def:standard}
  Suppose that the measure $\mu$ has compact support and is
  not a point mass, with extremes $m<M$. Denote
  $\ell_\mu\eqdef\log(M/m)$.
  Fix a level $L_+>1$ and denote $\ell\eqdef\log L_+$. The
  \emph{standardization} of $\mu$ at the level $L_+$ is the image measure (or
  pushforward) $\nu$ of $\mu$
  in terms of the power map
  \begin{equation}\label{eq:standardization}
    x\longmapsto\Bigl(\frac xm\Bigr)^{\tau},
  \end{equation}
  where
  \begin{equation}\label{eq:taudef}
    \tau\eqdef\frac{\log L_+}{\log(M/m)} ,
  \end{equation}
  such that
  \begin{equation*}
    \nu(B)=\mu\bigl(\{x\in\Rpos:\ (x/m)^{\tau}\in B\}\bigr)
  \end{equation*}
  for every Borel set $B\subset\Rpos$, i.e., $\nu$ is the law of
  $(X/m)^{\tau}$ under $\mu$.
  For a signal, the standardized values are $y_i=(x_i/m)^{\tau}$.
  Strictly speaking, $\nu=\nu_\mu$ depends on $\mu$, but we skip the
  subscript $\mu$ to simplify our notation.
\end{definition}

The measure $\nu$ is concentrated on the interval $[1,L_+]$, with $1$ and $L_+$ being its
extremes. By Theorem~\ref{thm:statgen}(i), $\Leh_\nu$ is a strictly
increasing bijection of $\R$ onto $(1,L_+)$.

\begin{definition}[Lehmer--Mellin--Lambert transform]\label{def:lml}
  Let $\mu$ be a compactly supported measure on $\Rpos$ that is
  not a point mass, and let $\nu$ be its standardization at the level
  $L_+$. Let $\Mellin_\nu(s)=\int_{\Rpos}x^{s-1}\dd\nu(x)$ be the
  Mellin transform of $\nu$, so that
  \begin{equation*}
    \Leh_\nu(s)=\frac{\Mellin_\nu(s+1)}{\Mellin_\nu(s)},
    \qquad s\in\R .
  \end{equation*}
  For $\alpha>0$ and $\beta\ge0$, introduce
  \begin{equation*}
    G(z)\eqdef z^{1/\alpha}e^{\beta z},
    \qquad 1\le z\le L_+ ,
  \end{equation*}
  and set
  \begin{equation}\label{eq:AC}
    C\eqdef\frac{1}{G(L_+)-e^{\beta}} >0 .
  \end{equation}
  We write $G$ for $G_{\alpha,\beta}$ to simplify the notation.
  The \emph{Lehmer--Mellin--Lambert (LML) transform} of $\mu$ at the
  level $L_+$ and the parameters $(\alpha,\beta)$ is defined as the map
  $\mu\mapsto F_S$, which corresponds to such a measure $\mu$,
  parameters $(\alpha,\beta)$ and level $L_+$, namely,
  \begin{equation}\label{eq:llF}
    F_S(s)\eqdef C\bigl(G(\Leh_\nu(s))-e^{\beta}\bigr),
    \qquad s\in\R .
  \end{equation}
\end{definition}

\begin{remark}\label{rem:C}
The constant $C$ is positive since $G$ increases on $[1,L_+]$
from $G(1)=e^{\beta}$ to $G(L_+)$. The transform is the composition
of three operations, the Mellin transform of the standardized
signal, the ratio of its values at consecutive arguments, and the
map $G$, whose inverse is expressed in terms of the principal real
branch $W_0$ of the Lambert $W$ function. Specifically, the inverse
of $G$ is not $W_0$ per se, but for $\beta>0$ it is given by
\begin{equation*}
  G^{-1}(u)=\frac{W_0(\alpha\beta u^{\alpha})}{\alpha\beta},
  \qquad e^{\beta}\le u\le G(L_+),
\end{equation*}
whereas
\begin{equation*}
  G^{-1}(u)=u^{\alpha}\qquad\text{for }\beta=0.
\end{equation*}
Its output
$F_S$ is a distribution function, as shown below, and the law that
$F_S$ defines is the object of the following definition.
\end{remark}

\begin{definition}[Class of Lehmer--Lambert distributions]\label{def:ll}
  Let $\mu$ be a compactly supported measure on $\Rpos$ that is
  not a point mass, let $L_+>1$ be a level, and assume that
  parameters $\alpha>0$ and
  $\beta\ge0$. The \emph{Lehmer--Lambert distribution} of $\mu$ with
  parameters $(\alpha,\beta)$ at level $L_+$ is defined as the probability law on
  $\R$ such that its distribution function is the function $F_S$ introduced by
  formula \eqref{eq:llF}. It is denoted by $\LL(\alpha,\beta)$, with the
  level $L_+$ and the signal $\mu$ being fixed throughout.

  A random
  variable $S\sim\LL(\alpha,\beta)$ is called a \emph{random suddency
  moment}. Since the value $\Leh_\nu(s)$ of the Lehmer transform at a
  fixed order $s$ is the Lehmer mean of order $s$ of the standardized
  signal, it is natural to call the random variable $Z\eqdef\Leh_\nu(S)$ the
  \emph{random Lehmer mean} of the signal.
\end{definition}

The standardization is indispensable for turning the curve into
a probability distribution. Indeed, prior to implementing such a
standardization, the Lehmer curve of $\mu$ increases from $m$ to
$M$, and these endpoints depend on the signal, so no fixed map can
send the range onto the unit interval for every signal. After the
standardization, by Theorem~\ref{thm:calculus}(i),(ii) and Theorem~\ref{thm:statgen}(i), the Lehmer curve of $\nu$ increases
from $1$ to the chosen level $L_+$ for every signal, and the map
$G$ increases on $[1,L_+]$ from $e^{\beta}$ to $G(L_+)$. Hence, the
expression on the right-hand side of \eqref{eq:llF} increases continuously from
$0$ to $1$ as $s$ runs over $\R$. Moreover, it is real-analytic, since
both $\Leh_\nu$ and $G$ are. Therefore, it constitutes a continuous
distribution function. Specifically, this distribution function is as
follows:
\begin{equation*}
  F_S(s)=\frac{\Leh_\nu(s)^{1/\alpha}e^{\beta\Leh_\nu(s)}-e^{\beta}}
  {L_+^{1/\alpha}e^{\beta L_+}-e^{\beta}} .
\end{equation*}

\begin{example}\label{ex:twopoint}
Let $\mu=\delta_m+\delta_M$ be a two-point measure with $m<M$. Then
\begin{equation*}
  \tau=\frac{\ell}{\log(M/m)},
\end{equation*}
and the standardization of $\mu$ is $\nu=\delta_1+\delta_{L_+}$.
A subsequent application of formula \eqref{eq:twoatomcurve} with $w_m=w_M$, $m=1$ and $M=L_+$ yields that
\begin{equation*}
  \Leh_\nu(s)=\frac{1+L_+^{\,s}}{1+L_+^{\,s-1}}=1+\frac{L_+-1}{1+e^{-\ell(s-1)}},
  \qquad s\in\R,
\end{equation*}
which increases from $1$ to $L_+$. The Lehmer--Mellin--Lambert transform
of $\mu$ at level $L_+$ and the values of parameters $(\alpha,\beta)$ is therefore
the following distribution function
\begin{equation*}
  F_S(s)=C\Bigl(\Bigl(1+\frac{L_+-1}{1+e^{-\ell(s-1)}}\Bigr)^{1/\alpha}
  \exp\Bigl\{\beta\Bigl(1+\frac{L_+-1}{1+e^{-\ell(s-1)}}\Bigr)\Bigr\}-e^{\beta}\Bigr),
  \qquad s\in\R .
\end{equation*}
At $\alpha=1$ and $\beta=0$, it reduces to $F_S(s)=(1+e^{-\ell(s-1)})^{-1}$,
i.e., $\LL(1,0)$ is the logistic law with location $1$ and scale
$1/\ell$. For general $(\alpha,\beta)$, the corresponding member of the family is
studied further in Corollary~\ref{cor:twopoint}. Theorem~\ref{thm:origin}
below does not concern a particular signal $\mu$; instead, it
identifies the closing map $G$ itself as the Lehmer curve of a
reference law, so that the distribution function \eqref{eq:llF} is a
composition of two Lehmer curves for every $\mu$.
\end{example}

The random Lehmer mean takes values on the interval $(1,L_+)$, and its
distribution function equals $C(G(z)-e^{\beta})$ for every signal.
The parameters therefore act on the random Lehmer mean, while the
signal enters only through the inverse Lehmer curve $\Leh_\nu^{-1}$ described in
Proposition~\ref{prop:inverse}. The map $G$ is a natural choice
for two reasons. First, it is itself a Lehmer curve, so that the
distribution function \eqref{eq:llF} is a composition of two Lehmer
curves. Secondly, its inverse is expressed in terms of the Lambert $W$ function, which provides the
quantile function in closed form. Other increasing maps are Lehmer
curves as well, and the composition principle applies to each of them.
We stress again that the map $G$ is the one that brings the Lambert $W$ function to the construction.

We emphasize that if $\Phi_1$ and $\Phi_2$ are two increasing
bijections of $[1,L_+]$ onto $[0,1]$, then the distribution functions
$\Phi_1\circ\Leh_\nu$ and $\Phi_2\circ\Leh_\nu$ are related by the map
$\Phi_2\circ\Phi_1^{-1}$, which does not depend on the signal. Hence,
all such laws carry the same information on the signal, namely, its
standardized Lehmer curve, and the choice of the closing map and of
its parameters is a convention which determines how this information
is displayed by the modes of the density, the moments and the entropy of the law. This
is the reason why the parameters are chosen rather than estimated
(see Section~\ref{sec:estimation} for more detail).

\begin{theorem}[Composition of two curves]
  \label{thm:origin}
  Let $\sigma^{2}>0$, and let $E$ and $R$ be two independent random variables, where $E$
  follows the mean one exponential distribution and $R$ follows a
  lognormal distribution, with $\log R$ having
  mean $\sigma^{2}/2$ and variance $\sigma^{2}$. Let $\rho$ be
  the law of the product $ER$. Then, the following assertions hold.
  \begin{enumerate}[label=\textup{(\roman*)},leftmargin=2.2em]
  \item For $s>0$ and $t>0$,
  \begin{equation}\label{eq:rhocurve}
    \Leh_\rho(s)=s\,e^{\sigma^{2}s}
    \quad\text{and hence}\quad
    \Leh_\rho^{-1}(t)=\frac{W_0(\sigma^{2}t)}{\sigma^{2}} .
  \end{equation}
  \item The law $\rho$
  generates the semigroup $\rho_t=\rho^{\boxtimes t}$, $t>0$, of the
  multiplicative convolution powers introduced in
  Theorem~\ref{thm:calculus}(iii), and
  $\Leh_{\rho_t}=\Leh_\rho^{\,t}$.
  \item Let $\mu$ and $\nu$ be as in Definition~\ref{def:lml}, and
  let $t=1/\alpha$ and $\sigma^{2}=\alpha\beta$. Then, $G=\Leh_{\rho_t}$, and
  the distribution function \eqref{eq:llF} takes the following form:
  \begin{equation}\label{eq:composition}
    F_S(s)=\frac{\Leh_{\rho_t}\bigl(\Leh_\nu(s)\bigr)-\Leh_{\rho_t}(1)}
    {\Leh_{\rho_t}(L_+)-\Leh_{\rho_t}(1)} .
  \end{equation}
  \item Let $V$ be another random variable uniformly distributed on
  $(\Leh_{\rho_t}(1),\Leh_{\rho_t}(L_+))$. Then
  \begin{equation*}
    \Leh_\nu^{-1}\bigl(\Leh_{\rho_t}^{-1}(V)\bigr)\sim\LL(\alpha,\beta).
  \end{equation*}
  \end{enumerate}
\end{theorem}

It is known that the random variable $\log(ER)$ is infinitely
divisible (see, e.g., Steutel and van Harn~\cite{steutel2004}), which
is the key to the proof of assertion (ii) given in
Appendix~\ref{app:proofs}. We also refer to Corless et
al.~\cite{corless1996} for the properties of the Lambert $W$
function, which emerges in assertion (i).
For $\beta=0$, i.e., for $\sigma^{2}=0$, the factor $R$ equals $1$,
$\rho$ is the exponential law, $\Leh_\rho(s)=s$ and $\Leh_\rho^{-1}(t)=t$,
which is the limit of $W_0(\sigma^{2}t)/\sigma^{2}$ as
$\sigma^{2}\downarrow0$, and assertions (ii)--(iv) remain valid.

The parameters of the Lehmer--Lambert distribution thereby acquire some meaning. Specifically, the number $t=1/\alpha$
counts the exponential--lognormal factors in the reference law, and
$\sigma^{2}=\alpha\beta$ is the variance of $\log R$, i.e., of the
logarithm of the lognormal factor $R$ in each of them.
The Lambert $W$ function arises because $W_0$ inverts $se^{\sigma^{2}s}$,
and the Omega constant $\Omega=W_0(1)$ solves $\Omega e^{\Omega}=1$.
It is the suddency moment at which the exponential--lognormal
product with $\sigma^{2}=1$ has unit Lehmer mean. The curve
$\Leh_\rho$ is defined for positive orders only, and the composition
uses $\Leh_{\rho_t}$ on $[1,L_+]$ alone.

Read as a recipe, representation \eqref{eq:composition}
says that any law $\rho$ with a known curve gives a distribution on
the suddency line employing the same composition. As a toy example,
the exponential reference
gives the uniform map, the lognormal reference gives the map
$e^{\sigma^{2}z}$, and the inverse curve of the lognormal, $\log z$,
gives a parameter-free law, which is the logarithmic limit of the
family. We concentrate on the exponential--lognormal case, which is a
natural composition in the sense that its quantile function is
expressed in terms of the Lambert $W$ function.

\begin{theorem}[Density and quantiles]
  \label{thm:basic}
  Let $S\sim\LL(\alpha,\beta)$ and $Z=\Leh_\nu(S)$. Then, the following
  assertions hold.
  \begin{enumerate}[label=\textup{(\roman*)},leftmargin=2.2em]
  \item The random Lehmer mean $Z$ is concentrated on the interval
    $(1,L_+)$ and has the following density:
    \begin{equation}\label{eq:lgdensity}
      f_Z(z)=C\Bigl(\frac1\alpha+\beta z\Bigr)z^{1/\alpha-1}e^{\beta z},
      \qquad 1<z<L_+ ,
    \end{equation}
    where the normalizing constant $C$ is defined by formula
    \eqref{eq:AC}.
  \item The suddency moment $S$ has the following density:
    \begin{equation}\label{eq:ll}
      f_S(s)=f_Z\bigl(\Leh_\nu(s)\bigr)\,\Cov_{\nu_{s-1}}\bigl(X,\log X\bigr),
      \qquad s\in\R .
    \end{equation}
  \item For $\beta>0$, the quantile function of $Z$ is
    \begin{equation}\label{eq:Qquantile}
      Q(p)=\frac{1}{\alpha\beta}\,
      W_0\Bigl(\alpha\beta\bigl(\tfrac{p}{C}+e^{\beta}\bigr)^{\alpha}\Bigr),
      \qquad 0<p<1 ,
    \end{equation}
    and at $\beta=0$ it becomes $Q(p)=(p/C+1)^{\alpha}$.
    The quantile function of $S$ is
    \begin{equation}\label{eq:quantile}
      F_S^{-1}(p)=\Leh_\nu^{-1}\bigl(Q(p)\bigr).
    \end{equation}
  \item The random variable $G(Z)$ is uniformly distributed on $[e^{\beta},G(L_+)]$.
    Conversely, let $U\sim\mathrm{Uniform}(0,1)$. Then
    \begin{equation}\label{eq:sampling}
      \Leh_\nu^{-1}\bigl(Q(U)\bigr)\sim\LL(\alpha,\beta).
    \end{equation}
  \item The survival function of $S$ is as follows:
    \begin{equation*}
      1-F_S(s)=C\bigl(G(L_+)-G(\Leh_\nu(s))\bigr),
    \end{equation*}
    whereas the hazard rate acquires the following form:
    \begin{equation*}
      h_S(s)=\frac{f_S(s)}{C\bigl(G(L_+)-G(\Leh_\nu(s))\bigr)} .
    \end{equation*}
  \end{enumerate}
\end{theorem}

Observe that the closed-form expression \eqref{eq:ll} for the density
contains two factors. The first factor depends on the
specified parameters and on the random Lehmer mean only, while the second one is
the escort covariance of the standardized signal, which is where the
structure of the signal enters. For a signal, per se, the second factor becomes
the power-sum expression, which emerges in \eqref{eq:powersumslope}, evaluated on the
standardized values. Sampling by this special representation
\eqref{eq:sampling} requires only the inversion of a monotone
analytic curve.

\begin{proposition}[Invariance under power maps]
  \label{prop:invariance}
  Let $\pi$ be the \emph{log-profile} of $\mu$, which is specified as the image
  measure of
  $\mu/\mu(\Rpos)$ under the map
  \begin{equation*}
    \theta(x)=\frac{\log x-\log m}{\ell_\mu}\in[0,1].
  \end{equation*}
  Denote the cumulant-generating function of $\pi$ by
  $K_\pi(t)=\log\int_0^1e^{t\theta}\dd\pi(\theta)$. Then, the following assertions hold.
  \begin{enumerate}[label=\textup{(\roman*)},leftmargin=2.2em]
  \item The logarithm of the Lehmer transform is as follows:
  \begin{equation}\label{eq:profilecurve}
    \Lambda_\nu(s)=K_\pi(\ell s)-K_\pi(\ell s-\ell).
  \end{equation}
  In particular, for a signal, the standardized values are $y_i=L_+^{\theta_i}$,
  where $\theta_i\eqdef\theta(x_i)$.
  \item The Lehmer--Lambert distribution depends on $\mu$ only through its
  log-profile. It is invariant under the power map transform
  \begin{equation}\label{eq:gaugegroup}
    x\longmapsto c\,x^{r},\qquad c,r>0,
  \end{equation}
  and under the multiplication of $\mu$ by a positive constant,
  and the log-profile is a maximal invariant of the joint action of
  these two operations.
  \item Conversely, the Lehmer--Lambert distribution at a fixed level
  and fixed values of the parameters $\alpha$ and $\beta$ completely determines the log-profile, in the sense that two
  signals have the same law if and only if their normalized
  empirical measures are related by a map
  \eqref{eq:gaugegroup}.
  \item Let $\check\nu$ be the standardization of the image measure
  of $\mu$ under the map $x\mapsto1/x$. Under this map,
  the log-profile is reflected, i.e., $\pi$ is replaced by its image
  under $\theta\mapsto1-\theta$, such that
  \begin{equation*}
    \Leh_{\check\nu}(s)=\frac{L_+}{\Leh_\nu(1-s)} .
  \end{equation*}
  \end{enumerate}
\end{proposition}

The power maps \eqref{eq:gaugegroup} are the changes of gain and of
power-law calibration of the signal. The converse statement
rests on the rigidity property of the Lehmer transform of a measure
with support bounded from above, which is proved in Appendix~\ref{app:proofs}.
Bounded support is essential here. For a lognormal law with
parameters $(m_0,\sigma^{2})$, all the measures with the density
\begin{equation*}
  1+\varepsilon\sin\Bigl(\frac{2\pi(\log x-m_0)}{\sigma^{2}}\Bigr),
  \qquad |\varepsilon|\le1,
\end{equation*}
with respect to it have the same Lehmer curve on $\R$, since their
partition functions differ from that of the lognormal law by the
$1$-periodic factor
\begin{equation*}
  1+\varepsilon e^{-2\pi^{2}/\sigma^{2}}\sin2\pi s
\end{equation*}
(see also Ataei~\cite{ataei2026}). Thus, the Lehmer curve inherits,
at all real orders, the classical indeterminacy of the lognormal
moment problem.

Representation
\eqref{eq:profilecurve} expresses the logarithm of the standardized
Lehmer transform in terms of the cumulant-generating function $K_\pi$
of the log-profile $\pi$, which is a probability measure on the unit
interval. In this representation, the argument of $K_\pi$ is $\ell s$,
and the level $L_+$ enters only through the length $\ell=\log L_+$ of
the increment of this argument. Accordingly, the random Lehmer mean
$Z=\Leh_\nu(S)$ is the exponential of the random increment
$K_\pi(\ell S)-K_\pi(\ell S-\ell)$ of $K_\pi$.

\begin{remark}[Inversion and discontinuity]\label{rem:map}
Two properties of the Lehmer--Mellin--Lambert transform, regarded
as a map on measures, should be recorded. First, on discrete
measures comprised of finitely many atoms, it can be inverted explicitly, up to the maps
\eqref{eq:gaugegroup} under which the law is invariant. Indeed, the
distribution function $F_S$ determines the curve
\begin{equation*}
  \Leh_\nu=G^{-1}\Bigl(\frac{F_S}{C}+e^{\beta}\Bigr),
\end{equation*}
and for a discrete measure comprised of $k$ atoms, the values of the curve at the orders
$1,\dots,2k-1$ provide the moments
\begin{equation*}
  \frac{Z_\nu(j)}{Z_\nu(0)}=\prod_{i=1}^{j}\Leh_\nu(i),\qquad 1\le j\le 2k-1,
\end{equation*}
of the probability measure $\nu/\nu(\Rpos)$, which suffice to recover a
discrete probability measure comprised of $k$ atoms.
More generally, the values $\Leh_\nu(1),\Leh_\nu(2),\dots$ determine
the entire moment sequence $Z_\nu(j)/Z_\nu(0)$, $j\ge0$, of the
probability measure $\nu/\nu(\Rpos)$ on $[1,L_+]$, which in turn
determines this measure by the Hausdorff moment problem (see, e.g.,
Feller~\cite{feller1971}). Hence, the transform is
invertible on all compactly supported measures, up to the maps
\eqref{eq:gaugegroup}, and only its values at the positive integers
are needed for the inversion.

Secondly, the transform is not
continuous with respect to the weak convergence of measures. Namely,
we exhibit below measures $\mu_\varepsilon$ such that
$\mu_\varepsilon\Rightarrow\mu$ as $\varepsilon\downarrow0$, whereas the
Lehmer--Lambert laws of $\mu_\varepsilon$ do not converge to the
Lehmer--Lambert law of $\mu$ (in fact, they do not converge to any
probability law, since a fixed fraction of their probability mass
escapes to infinity). The reason is that the
standardization is anchored at the extremes of the support. To this
end, let
$M_1>M$ and $\mu_\varepsilon=\mu+\varepsilon\delta_{M_1}$ with
$\varepsilon>0$, so that $\mu_\varepsilon\Rightarrow\mu$ as
$\varepsilon\downarrow0$. The standardization of $\mu_\varepsilon$ employs the
exponent $\tau'=\log L_+/\log(M_1/m)<\tau$ for every $\varepsilon$. Let
$\nu'$ be the image of $\mu$ under the map $x\mapsto(x/m)^{\tau'}$,
whose extremes are $1$ and $L_+'=(M/m)^{\tau'}<L_+$. Then, for every
fixed $s$ and as $\varepsilon\downarrow0$, the value at $s$ of the
distribution function of the Lehmer--Lambert law of $\mu_\varepsilon$
converges to
\begin{equation*}
  C\bigl(G(\Leh_{\nu'}(s))-e^{\beta}\bigr)\le C\bigl(G(L_+')-e^{\beta}\bigr)<1.
\end{equation*}
Thus, the limit of these distribution functions is defective, and
an atom of an arbitrarily
small mass, which is located beyond the maximum, displaces the fraction
$C(G(L_+)-G(L_+'))$ of the probability mass to infinity. In
particular, the
Lehmer--Lambert law of a sample is sensitive to its extreme values.
\end{remark}

The discontinuity exhibited in Remark~\ref{rem:map} is produced by a
change of the extremes of the support. Once the extremes converge,
the transform is continuous, as the following proposition shows.

\begin{proposition}[Continuity]\label{prop:cont}
Let $\mu_n$, $n\ge1$, and $\mu$ be finite measures with compact
support in a common compact subset of $\Rpos$. Assume that none of
them is a point mass, and that $m<M$ are the extremes of $\mu$. Suppose
that $\mu_n\Rightarrow\mu$, $\min\supp\mu_n\to m$ and
$\max\supp\mu_n\to M$. Fix a level $L_+$ and parameters
$(\alpha,\beta)$, and denote by $F_S^{(n)}$ and $F_S$ the distribution
functions of the Lehmer--Lambert laws of $\mu_n$ and $\mu$,
respectively. Then, $F_S^{(n)}$ converges to $F_S$ uniformly on $\R$.
Moreover,
\begin{equation*}
  \bigl(F_S^{(n)}\bigr)^{-1}(p)\longrightarrow F_S^{-1}(p)
  \qquad\text{for every } p\in(0,1).
\end{equation*}
In particular, these convergences hold almost surely for the
empirical measures of an i.i.d.\ sample from a compactly supported law
on $\Rpos$ that is not a point mass.
\end{proposition}

Thus, the Lehmer--Lambert law of a sample from a compactly supported
law converges, together with its quantiles, to the Lehmer--Lambert law
of the population as the sample size grows. In contrast, for a sample
from a law with unbounded support, the law of the suddency moment is
defined for each sample size, but it has no limit as the sample size
grows, since the range of the logarithms of the observations grows
without bound, so that the log-profile of the sample degenerates.

Several special members and limiting cases of the family deserve
a separate consideration, since they are the ones for which the law
is parameter-free or admits a fully explicit description. Two of them involve the extreme logarithmic gaps of the
standardized signal. In terms of the extremes $m$, $M$ of the support
of a finitely supported measure $\mu$ and of the neighbouring support
points $M'$ and $m'$ introduced in Theorem~\ref{thm:statgen}(ii),
the gaps are
defined as follows:
\begin{equation}\label{eq:gaps}
  r_+\eqdef\tau\log\frac{M}{M'}
  \quad\text{and}\quad
  r_-\eqdef\tau\log\frac{m'}{m},
\end{equation}
where the exponent $\tau=\log L_+/\log(M/m)$ of the standardization
\eqref{eq:standardization} is defined by formula \eqref{eq:taudef}.

\begin{proposition}[Special cases and limits]
  \label{prop:limits}
  The three-parameter family includes the following special members and exhibits some particular limits:
  \begin{enumerate}[label=\textup{(\roman*)},leftmargin=2.2em]
  \item At $\beta=0$,
    \begin{equation*}
      F_S(s)=\frac{\Leh_\nu(s)^{1/\alpha}-1}{L_+^{1/\alpha}-1},
    \end{equation*}
    and $Z^{1/\alpha}\sim\mathrm{Uniform}(1,L_+^{1/\alpha})$. In particular, at
    $\alpha=1$ and $\beta=0$, the random Lehmer mean is uniformly
    distributed on the interval $(1,L_+)$.
  \item At $\beta=0$ and as $\alpha\to\infty$,
    \begin{equation*}
      F_S(s)\longrightarrow\frac{\log\Leh_\nu(s)}{\log L_+}
      \qquad\text{for every } s\in\R.
    \end{equation*}
    The limit is the distribution function of the \emph{Jeffreys law} of $\nu$. In particular, for $\mu$ per se
    (i.e., without standardization), the Jeffreys law becomes a
    parameter-free law, namely, the law with the following
    distribution function:
    \begin{equation}\label{eq:jeffreysraw}
      F^{J}_\mu(s)\eqdef\frac{\Lambda_\mu(s)-\log m}{\ell_\mu} .
    \end{equation}
    If $S\sim F^{J}_\mu$, then $F^{J}_\mu(S)\sim\mathrm{Uniform}(0,1)$,
    and in view of
    \begin{equation*}
      F^{J}_\mu(s)=\frac{\log\Leh_\mu(s)-\log m}{\ell_\mu},
    \end{equation*}
    the random
    variable $\log\Leh_\mu(S)$ is uniformly distributed on $(\log m,\log M)$.
    Hence, $\Leh_\mu(S)$ is log-uniform, and
    \begin{equation*}
      \E\bigl[\Leh_\mu(S)\bigr]=\frac{1}{\ell_\mu}\int_{\log m}^{\log M}e^{y}\dd y=\frac{M-m}{\ell_\mu},
    \end{equation*}
    which is the logarithmic mean of the extremes $m$ and $M$.
  \item Let $L_+=1+\Omega$ and $\Leh_\rho(y)=ye^{y}$, which is the reference curve
    with $\sigma^{2}=1$. Then
    \begin{equation*}
      F_S(s)=\Leh_\rho\bigl(\Leh_\nu(s)-1\bigr)
    \end{equation*}
    is a distribution function of the \emph{canonical Omega law}, and
    \begin{equation*}
      Y\eqdef\Leh_\nu(S)-1\overset{d}{=}W_0(U)
    \end{equation*}
    with $U\sim\mathrm{Uniform}(0,1)$. The
    moments of $Y$ are polynomials in $\Omega$ and $\Omega^{-1}$.
  \item Let $\mu$ be finitely supported, with the masses $w_M$
    and $w_{M'}$ being those introduced in Theorem~\ref{thm:statgen}(ii),
    i.e., $w_M$ is the mass of the maximum $M$ of the support, and
    $w_{M'}$ is the mass of the largest support point $M'$ below $M$. Let $r_+$ be the
    upper gap considered in formula \eqref{eq:gaps}. Put
    \begin{equation}\label{eq:lambdaa}
      \lambda=\beta+\frac{1}{\alpha L_+}
      \quad\text{and}\quad
      a_+=L_+\bigl(e^{r_+}-1\bigr)\frac{w_{M'}}{w_M} .
    \end{equation}
    For fixed level and signal, and as $\lambda\to\infty$,
    \begin{equation*}
      \lambda(L_+-Z)\xrightarrow{d}E
    \end{equation*}
    and
    \begin{equation*}
      r_+S-\log(a_+\lambda)\xrightarrow{d}-\log E,
    \end{equation*}
    where $E\sim\mathrm{Exp}(1)$, the exponential law with mean one,
    so that $-\log E$ has the standard Gumbel law, which is
    reviewed in Appendix~\ref{app:laws}. This
    covers the cases where $\beta\to\infty$ or $\alpha\downarrow0$.
  \item For fixed values of $(\alpha,\beta)$ and as $L_+\downarrow1$,
    the product $\tau S$, with $\tau$ defined by formula
    \eqref{eq:taudef},
    converges in law to the random variable $T$ with density
    \begin{equation}\label{eq:infoprofile}
      f_T(u)=\frac{K_\mu''(u)}{\ell_\mu},\qquad u\in\R.
    \end{equation}
  \item In contrast to assertion (iv), let $\nu$ have no atom at $L_+$, and let
    the function $t\mapsto\nu\bigl((L_+-t,L_+]\bigr)$ be regularly varying at
    $0$ with index $\kappa>0$, which holds with $\kappa=k+1$ if $\nu$ has
    a density $f(y)\sim c(L_+-y)^{k}$ as $y\uparrow L_+$, $k>-1$. Then, for
    fixed level and signal, and as $\lambda\to\infty$,
    \begin{equation*}
      \frac{S}{\lambda}\xrightarrow{d}\frac{\kappa L_+}{E},
    \end{equation*}
    where $E\sim\mathrm{Exp}(1)$, so that the limit has the Fr\'echet law
    with index one and scale $\kappa L_+$.
  \end{enumerate}
\end{proposition}

We refer to Bingham, Goldie and Teugels~\cite{bingham1987} for the
theory of regular variation, which is used in assertion (vi). Thus,
the location of the law grows like $\log\lambda$ for a finitely
supported signal, by assertion (iv), and like $\lambda$ for a signal with
regularly varying mass at its maximum, by assertion (vi).

The Jeffreys law, which emerges in Proposition~\ref{prop:limits}(ii), is named after the Jeffreys divergence
of the basic identity \eqref{eq:jeffreysslope}, which is its density
up to the constant factor $1/\ell$, and not after the Jeffreys prior
of the escort family, which is proportional to the square root of
the Fisher information. The density $f_T$, which emerges in formula
\eqref{eq:infoprofile}, of the
small-range limit of Proposition~\ref{prop:limits}(v) is the Fisher information of the escort family
of the raw signal, read as a probability density.
The Jeffreys law of $\nu$ at level $L_+$ and the Jeffreys law of $\mu$
are related as follows. If $T$ is the random variable with the density
\eqref{eq:infoprofile}, i.e., the information profile of $\mu$
considered in Theorem~\ref{thm:jeffreys} below, then the Jeffreys law of
$\nu$ is the law of $T/\tau+U$, where $U\sim\mathrm{Uniform}(0,1)$ is
independent of $T$, since
\begin{equation*}
  K_\nu''(u)=\tau^{2}K_\mu''(\tau u),\qquad u\in\R.
\end{equation*}
The
Jeffreys law of $\mu$ is free of $(\alpha,\beta,L_+)$, but it is invariant
under dilations of the signal only, whereas the Jeffreys law of $\nu$
depends on $L_+$ and is invariant under all the power maps
\eqref{eq:gaugegroup} of Proposition~\ref{prop:invariance}.

The canonical Omega law of Proposition~\ref{prop:limits}(iii) does not require a normalization. It
is not a member of the family, whose map at $\alpha=\beta=1$ is
$ze^{z}$ rather than $(z-1)e^{z-1}$, but it comes from the
composition principle of Theorem~\ref{thm:origin} with the argument
of the reference curve translated by one.

The condition
$\alpha\le1$ plays a special role in the present theory. It is the condition
under which the density of the random Lehmer mean is increasing for
every $\beta\ge0$ and every level. It is also a sufficient condition for the
family to be monotone in $\alpha$ with respect to the likelihood-ratio order, i.e., the
order of two laws in which the ratio of their densities is monotone
(the sharp condition is given in Theorem~\ref{thm:shape}(iii) below).
By Theorem~\ref{thm:origin}, it is also the condition $t\ge1$ that
the reference law contains at least one whole exponential--lognormal
factor. For this reason, the shape and ordering results for the family are
stated for $\alpha\le1$, apart from the domination of the
logarithmic limit, which holds for every $\alpha$. The logarithmic
limit of Proposition~\ref{prop:limits}(ii) corresponds to $\alpha\to\infty$. It is the member
whose density, mean and tails are all expressed in closed form by virtue of
the Fisher information of the escort family. Hence, it is studied
on its own.

\begin{figure}[!t]
  \centering
  \includegraphics[width=.85\textwidth]{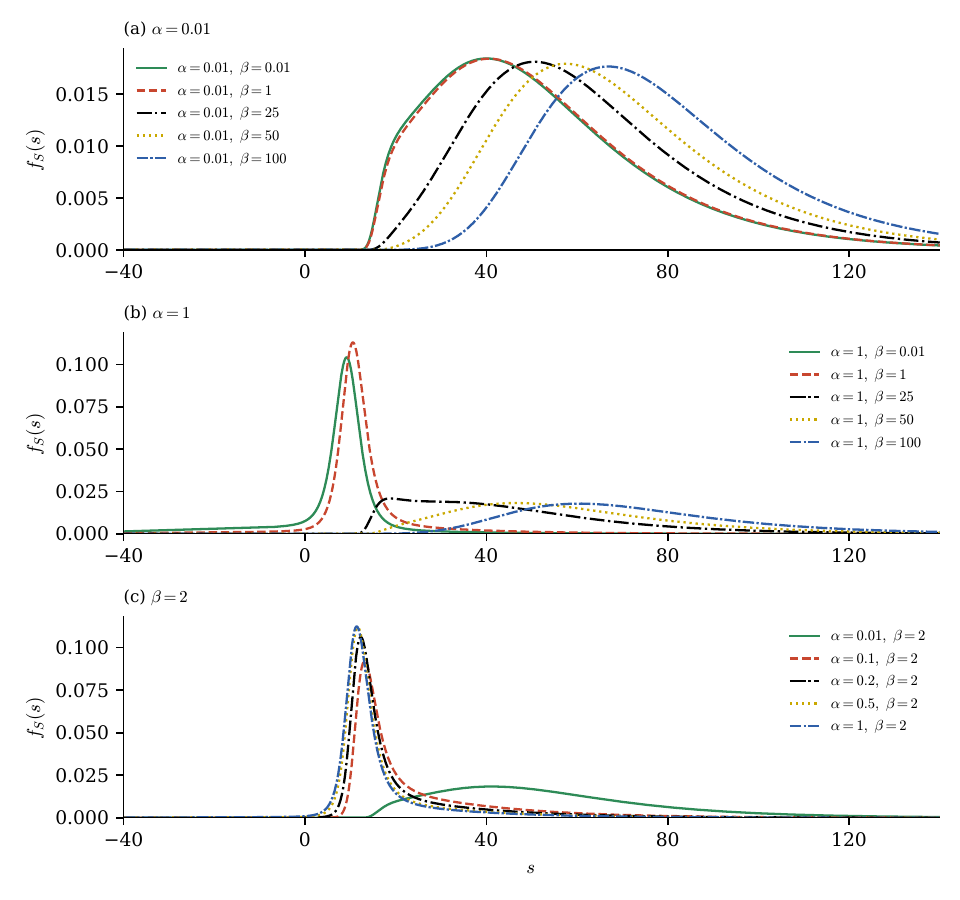}
  \caption{Densities of a sample EEG signal at $L_+=e$. (a) $\alpha=0.01$ and
    $\beta$ varying. (b) $\alpha=1$ and $\beta$ varying. (c) $\beta=2$
    and $\alpha$ varying.}
  \label{fig:1}
\end{figure}

Figure~\ref{fig:1} displays the densities of one signal, namely,
a sample EEG recording of the kind analysed in
Section~\ref{sec:estimation}, at
the level $L_+=e$ for several parameter pairs, and its three panels
illustrate the two factors of the density formula \eqref{eq:ll}.
The second factor, i.e., the escort covariance of the signal, does not
depend on the parameters, and it produces the sharp peak visible
in panels (b) and (c) at a concavity episode of the curve, whose
location is the same for every parameter pair. The first factor,
i.e., the density of the random Lehmer mean evaluated along the curve,
is the only place where the parameters enter, and it is increasing
in the likelihood-ratio order as $\beta$ increases or as $\alpha$
decreases within $(0,1]$, which moves mass toward higher suddency and spreads the
law along the suddency line.

The two parameters act on the law mainly through the combination
$\lambda=\beta+1/(\alpha L_+)$ of Proposition~\ref{prop:limits}(iv).
Indeed, the first limit relation of Proposition~\ref{prop:limits}(iv)
holds for every signal and involves the parameters only through
$\lambda$. Hence, for large values of $\lambda$, the laws of the random
Lehmer mean which correspond to the same value of $\lambda$ are close
to each other, and so are the corresponding laws of $S$, since the
bijection $\Leh_\nu^{-1}$ preserves the total variation distance. In
this sense, at a fixed level, the family is effectively a
one-parameter family. The
panels of Figure~\ref{fig:1} show the three regimes of this combination. Specifically,
when $\alpha$
is small, the term $1/(\alpha L_+)$ dominates $\lambda$, and
moderate changes of $\beta$ leave the law nearly unchanged, as in
panel (a). When $\alpha$ is of order one, the term $\beta$
dominates, and $\beta$ governs the law, as in panel (b). For a fixed
$\beta$, the law is insensitive to $\alpha$ as long as
$1/(\alpha L_+)$ is small compared to $\beta$, and it changes
only if $\alpha$ is small enough for the two terms to be
comparable, as in panel (c).

\section{Properties of the Lehmer--Lambert distribution}\label{sec:properties}

Throughout this section, $S\sim\LL(\alpha,\beta)$ with arbitrary
admissible values of parameters $\alpha$ and $\beta$, and
$Z=\Leh_\nu(S)$. For the derivation of the tail asymptotics, extreme-value and generating-function results, we
assume that $\mu$ is finitely supported, i.e., it is a finite sum of
point masses, which is the case of a sample with multiplicities; the
standardization preserves the masses. We use the masses
$w_M,w_{M'},w_m,w_{m'}$ introduced in Theorem~\ref{thm:statgen}(ii) and write $r_\pm$ for the
extreme logarithmic gaps considered in formula \eqref{eq:gaps}. We say
that a sample has \emph{distinct extremes} when its minimum and
maximum are each attained just once; ties in the interior are allowed.
For a sample with distinct extremes, $w_M=w_m=1$, whereas $w_{M'}$
and $w_{m'}$ are the multiplicities of the second largest and of the
second smallest distinct values of the sample, respectively.
In particular, a two-point sample $(m,M)$ with $m<M$ has distinct
extremes, in which case $M'=m$ and $m'=M$.

We also
recall that a law with density $f$ dominates a law with density
$g$ in the likelihood-ratio order, written $\ge_{\lr}$, when $f/g$
is nondecreasing on the common support, and that this order implies
the usual stochastic order $\ge_{\st}$, i.e., the pointwise order of the
survival functions; see Shaked and
Shanthikumar~\cite{shaked2007}. The
log-derivative of the density of the random Lehmer mean is
\begin{equation}\label{eq:psi}
  \psi(z)\eqdef\frac{\dd}{\dd z}\log f_Z(z)
  =\frac{\alpha\beta}{1+\alpha\beta z}+\frac{1-\alpha}{\alpha z}+\beta .
\end{equation}
A \emph{concavity episode} of the curve $\Leh_\nu$ is a maximal
closed interval on which $\Leh_\nu''\le0$, i.e., on which the curve is
concave.

\begin{theorem}[Shape]\label{thm:shape}
  The density of the random Lehmer mean and the law of $S$ have
  the following shape properties:
  \begin{enumerate}[label=\textup{(\roman*)},leftmargin=2.2em]
  \item For $\alpha\le1$, the density $f_Z$ is nondecreasing and
    log-concave and $G$ is convex, for every $\beta\ge0$ and every $L_+$,
    strictly so unless $\alpha=1$ and $\beta=0$. For $\alpha>1$, this
    fails when $\beta$ is small.
  \item For $\alpha\le1$, every mode of $S$ satisfies
    \begin{equation*}
      \frac{\Leh_\nu''(s)}{\Leh_\nu'(s)}=-\Leh_\nu'(s)\,\psi\bigl(\Leh_\nu(s)\bigr)\le0 ,
    \end{equation*}
    with equality only when $\alpha=1$ and $\beta=0$, so the modes
    lie in the closed concavity episodes of the curve.
  \item The family increases in the likelihood-ratio order as $\beta$
    increases, for every $\alpha>0$, and $\LL(\alpha',\beta)\ge_{\lr}\LL(\alpha,\beta)$
    whenever $\alpha'<\alpha$ and $\alpha'^{-1/2}+\alpha^{-1/2}\ge1$ (in
    particular, whenever $\alpha'\le1$ or $\alpha\le4$). Every member,
    for every $\alpha>0$ and $\beta\ge0$, dominates the Jeffreys law $S_J$ of
    $\nu$,
    \begin{equation*}
      S\ge_{\lr}S_J ,
    \end{equation*}
    so that the Jeffreys law is the minimal element of the
    family extended by its logarithmic limit in this order.
    For a sample with distinct extremes, $\E[S]\ge\tfrac12$.
  \end{enumerate}
\end{theorem}

For $\alpha\le1$, the modes of the law lie where the curve is concave,
i.e., to the right of an inflection point of the curve, at which the
escort covariance has peaked. This is a necessary condition only. For
a finitely supported measure, the last concavity episode of the curve
is a half-line, and the map $G$ shifts the modes to the right as the
combination $\lambda=\beta+1/(\alpha L_+)$ of
Proposition~\ref{prop:limits}(iv) grows, since by
Proposition~\ref{prop:limits}(iv) the law concentrates near
$\log(a_+\lambda)/r_+$ as $\lambda\to\infty$. The precise location of
the modes is given by the mode equation of
Proposition~\ref{prop:modes} below. If the reciprocal $R=1/\Leh_\nu'$
of the escort covariance is convex, the law is unimodal, whereas
otherwise several modes may occur within one concavity episode. For
instance, for the signal $(1,6,6,6,6,6,10)$ at
$(\alpha,\beta,L_+)=(\tfrac12,2,e)$, the curve $\Leh_\nu$ has a single
inflection point, at $s\approx-1.125$, whereas the density $f_S$ has
two modes, at $s\approx0.740$ and $s\approx11.252$, which are separated
by a local minimum at $s\approx5.125$ (see also
Section~\ref{sec:estimation} for the bimodal laws of EEG channels).
When $(\alpha,\beta)$ is close to $(1,0)$, the density of the random
Lehmer mean is nearly flat, $f_S$ is nearly proportional to the escort
covariance, and the modes are located near the inflection points of
the curve. For the Jeffreys
law, the stationary points can be located exactly (see
Theorem~\ref{thm:jeffreys}(ii)). For $\alpha\le1$, the random Lehmer mean has an
increasing hazard rate, unbounded at $L_+$.

\begin{proposition}[Mode equation and unimodality]\label{prop:modes}
Let $\mu$ be compactly supported and not a point mass, let
$\alpha\le1$ and $\beta\ge0$, let $\psi$ be the logarithmic derivative
\eqref{eq:psi} of the density of the random Lehmer mean, and put
$R(s)\eqdef1/\Leh_\nu'(s)$, $s\in\R$. Then, the
following assertions hold.
\begin{enumerate}[label=\textup{(\roman*)},leftmargin=2.2em]
\item The stationary points of the density $f_S(s)$ are the solutions of
  the mode equation
  \begin{equation}\label{eq:modeequation}
    R'(s)=\psi\bigl(\Leh_\nu(s)\bigr),
  \end{equation}
  and at each of them
  \begin{equation*}
    \psi(L_+)\le R'(s)\le\psi(1).
  \end{equation*}
\item If $R(s)$ is convex on $\R$, then $f_S(s)$ has exactly one stationary
  point, which is its global maximum, so that the law $\LL(\alpha,\beta)$
  is unimodal.
\item Every local minimum of $f_S(s)$ belongs to the closure of the set
  $\{s\in\R:\ R''(s)<0\}$. In particular, the law can have more than one
  mode only if $R(s)$ is not convex.
\item For a two-point measure $\mu=w_m\delta_m+w_M\delta_M$,
  \begin{equation*}
    R(s)=\frac{2+2\cosh\bigl(\ell(s-s_0)\bigr)}{(L_+-1)\ell},
    \qquad s_0=1+\frac1\ell\log\frac{w_m}{w_M},
  \end{equation*}
  which is a convex function of $s$. Hence, the law $\LL(\alpha,\beta)$ of a two-point
  measure is unimodal for every $\alpha\le1$ and $\beta\ge0$.
\end{enumerate}
\end{proposition}

The mode equation \eqref{eq:modeequation} holds for every $\alpha>0$,
since it is merely the equation $(\log f_S(s))'=0$ rewritten by means of
the identity
\begin{equation*}
  \bigl(\log f_S(s)\bigr)'=\Leh_\nu'(s)\,\bigl[\psi\bigl(\Leh_\nu(s)\bigr)-R'(s)\bigr],
  \qquad s\in\R.
\end{equation*}
The link
between the modes and the concavity of the curve is, however, specific
to $\alpha\le1$. For instance, for the Jeffreys limit $\alpha\to\infty$,
$\beta=0$, the density of the random Lehmer mean is proportional to
$1/z$, so that $\psi(z)=-1/z<0$, and the modes lie where $\Leh_\nu$ is
convex.

The likelihood-ratio
order implies the usual stochastic order, so that every quantile of $S$,
and $\E[S]$ when finite, increases in $\beta$ and decreases in
$\alpha$ as long as the two values $\alpha'<\alpha$ of $\alpha$
compared satisfy $\alpha'^{-1/2}+\alpha^{-1/2}\ge1$. Such a restriction on $\alpha$ is needed, since
for $\alpha>\alpha'>1$ with $\alpha'^{-1/2}+\alpha^{-1/2}<1$, which
requires $\alpha>4$, the order is reversed when $\beta$ lies in a window
bounded away from zero, as shown in the proof of
Theorem~\ref{thm:shape}(iii) in Appendix~\ref{app:proofs}. The bound $\E[S]\ge\tfrac12$ is inherited from the Jeffreys
law, whose mean is $\tfrac12$ for every sample with distinct
extremes.

\begin{theorem}[Tail asymptotics and generating function]
  \label{thm:tails}
  Let $\mu$ be a finite measure on $\Rpos$ having a finite support.
  Denote
  \begin{equation*}
    c_+\eqdef f_Z(L_+)\,L_+\bigl(e^{r_+}-1\bigr)\frac{w_{M'}}{w_M}
    \quad\text{and}\quad
    c_-\eqdef f_Z(1)\bigl(1-e^{-r_-}\bigr)\frac{w_{m'}}{w_m}.
  \end{equation*}
  Then, the following assertions hold:
  \begin{enumerate}[label=\textup{(\roman*)},leftmargin=2.2em]
  \item As $s\to\infty$,
    \begin{equation}\label{eq:tails}
      1-F_S(s)=c_+e^{-r_+s}\bigl(1+O(e^{-\delta_+ s})\bigr),
    \end{equation}
    and
    \begin{equation}\label{eq:tails2}
      F_S(-s)=c_-e^{-r_-s}\bigl(1+O(e^{-\delta_- s})\bigr),
    \end{equation}
    where $\delta_+>0$ and $\delta_->0$ are constants.
  \item The density exhibits the following exponential decay as
    $s\to\infty$:
    \begin{equation*}
      f_S(s)\sim r_+c_+e^{-r_+s},
    \end{equation*}
    and the hazard
    rate tends to $r_+$.
  \item The quantiles possess the following asymptotics as $p\uparrow1$:
    \begin{equation*}
      F_S^{-1}(p)=\frac{1}{r_+}\log\frac{c_+}{1-p}+o(1).
    \end{equation*}
  \item The moment-generating function $M_S(t)=\E[e^{tS}]$ is finite
    for $-r_-<t<r_+$ and diverges otherwise. The cumulant-generating
    function $K_S=\log M_S$
    is strictly convex and steep at both ends. Specifically,
    \begin{equation}\label{eq:abelian}
      \lim_{t\uparrow r_+}(r_+-t)\,M_S(t)=r_+c_+
      \quad\text{and}\quad
      \lim_{t\downarrow-r_-}(t+r_-)\,M_S(t)=r_-c_- .
    \end{equation}
  
  \end{enumerate}
\end{theorem}

The tail rates $r_\pm$ are completely determined by the two extreme gaps of the signal (and by
nothing else in its interior), whereas the constants $c_\pm$ also
involve the mass ratios and the parameters. The presence of the suddency mass
located far away from the origin certifies isolated extremes, and the rates $r_\pm$ are scale-free
measures of that isolation. The near-coincidence of the two largest
(or of the two smallest) values of the signal makes the
corresponding rate small and the tail long. The Abelian relations \eqref{eq:abelian}
are the counterpart, for
the moment-generating function of the suddency moment, of the
Abelian tail law established by Ataei~\cite{ataei2026}, which
describes the behaviour of the Lehmer transform of a measure with a
power-law tail as the order approaches the tail index.

The proof of assertion (i), deferred to Appendix~\ref{app:proofs},
identifies $\delta_\pm$ as the smaller of
the leading rate and the next logarithmic gap of the standardized
signal at the corresponding end. It also gives more
than just the leading term, namely, a convergent
Dirichlet series of exponentials for the survival function at large
$s$, whose rates belong to the additive semigroup generated by the
logarithmic distances of the atoms of the standardized signal to its
maximum, with the leading rate $r_+$, and likewise for
the left tail with the rate $r_-$.

\begin{figure}[t]
  \centering
  \includegraphics[width=\textwidth]{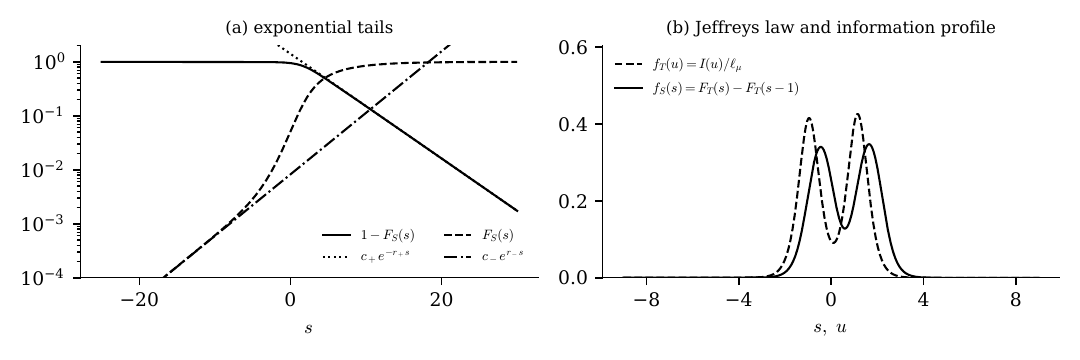}
  \caption{(a) Tails of the law of the signal $(1,1.3,1.9,2.4,3)$ at
    $(\alpha,\beta,L_+)=(0.6,1.3,3)$ and the asymptotes of the tail
    relations \eqref{eq:tails} and \eqref{eq:tails2}, with
    $r_+=\log(3/2.4)\approx0.223$, $r_-=\log1.3\approx0.262$,
    $c_+\approx1.408$ and $c_-\approx0.008$. (b) Jeffreys law and information profile of a
    sample on three scales.}
  \label{fig:2}
\end{figure}

The moments of the random Lehmer mean can be expressed in
terms of Kummer's confluent hypergeometric function, which emerges in
representation \eqref{eq:Mdef} below, and obey a recurrence
relationship. Specifically, for given $a\in\C$ and $\gamma\in\C$, define
\begin{equation}\label{eq:Mdef}
  M_\gamma(a)\eqdef\int_1^{L_+}z^{a-1}e^{\gamma z}\dd z
  =\frac{L_+^{a}}{a}\,{}_1F_1(a;a+1;\gamma L_+)-\frac1a\,{}_1F_1(a;a+1;\gamma).
\end{equation}
Hereinafter, ${}_1F_1$ denotes Kummer's confluent hypergeometric
function (see, e.g., \cite{dlmf}). Evidently, the integral is an entire function of $(a,\gamma)$, since
the integration interval is bounded away from the
origin, and the Kummer representation holds for $a\notin\{0,-1,-2,\dots\}$, with the
singularities of its two terms at these points cancelling out.
For $k\ge0$, set
\begin{equation}\label{eq:aEk}
  a\eqdef\frac1\alpha
  \quad\text{and}\quad
  H_k\eqdef C\bigl(L_+^{k}G(L_+)-e^{\beta}\bigr),
\end{equation}
so that $H_0=1$.

\begin{theorem}[Moments and entropy]
  \label{thm:moments}
  The moments of the random Lehmer mean and the entropies of $Z$
  and $S$ are as follows:
  \begin{enumerate}[label=\textup{(\roman*)},leftmargin=2.2em]
  \item For arbitrary complex values of $w$ and $t$, with $M_\gamma$
    defined by formula \eqref{eq:Mdef},
    \begin{equation}\label{eq:lgmoments}
      \E[Z^{w}]=C\bigl(L_+^{w}G(L_+)-e^{\beta}\bigr)-wC\,M_\beta(w+a),
    \end{equation}
    and
    \begin{equation}\label{eq:lgmgf}
      \E\bigl[e^{tZ}\bigr]=C\bigl(e^{tL_+}G(L_+)-e^{t+\beta}\bigr)-tC\,M_{\beta+t}(a+1).
    \end{equation}
    Also, both expressions \eqref{eq:lgmoments} and \eqref{eq:lgmgf} are the entire functions of $w$ and of $t$, respectively.
  \item For $\beta>0$, the moments $m_k=\E[Z^{k}]$ satisfy
    \begin{equation}\label{eq:m1}
      m_1=H_1-\frac1\beta+\frac{a}{\beta}\,C\,M_\beta(a),
    \end{equation}
    and, for $k\ge2$,
    \begin{equation}\label{eq:momentrec}
      m_k=H_k+\frac{k\,a}{\beta(k-1)}\,H_{k-1}
      -\frac{k\,(k-1+a)}{\beta(k-1)}\,m_{k-1}.
    \end{equation}
    All the moments and cumulants are explicit functions of
    $(\alpha,\beta,L_+)$ and of the single value $M_\beta(1/\alpha)$.
    At $\beta=0$, the moments are elementary, namely,
    \begin{equation*}
      m_k=\frac{a\,(L_+^{k+a}-1)}{(k+a)(L_+^{a}-1)},\qquad k\ge1 .
    \end{equation*}
  
  \item The differential entropies satisfy the following relationships:
    \begin{equation*}
      h(Z)=-\log C-\E\log\Bigl(\frac1\alpha+\beta Z\Bigr)
      -\Bigl(\frac1\alpha-1\Bigr)\E[\log Z]-\beta\E[Z],
    \end{equation*}
    and
    \begin{equation}\label{eq:entropy}
      h(S)=h(Z)-\E\bigl[\log\Cov_{\nu_{S-1}}(X,\log X)\bigr].
    \end{equation}
  \end{enumerate}
\end{theorem}

In view of formula \eqref{eq:Mdef}, the recursive relationship
\eqref{eq:momentrec} is equivalent to a relation between the values
$M_\beta(k+a)$ and $M_\beta(k+a+1)$, i.e., between Kummer's functions
${}_1F_1(a';a'+1;\cdot)$ whose first two parameters are shifted by one.
Relations of this kind are usually referred to as the contiguous relations for
Kummer's function (see, e.g., \cite{dlmf}).
The entropy of $S$ is a signal-free constant minus the mean
logarithmic escort covariance of the signal, which measures the
average log-dispersion of the signal under tilting. Both $\E[S]$ and
$h(S)$ can be represented as integrals with respect to the density of the random
Lehmer mean over the finite interval $(1,L_+)$, by the change of variables $z=\Leh_\nu(s)$. Namely,
\begin{equation}\label{eq:featuresZ}
  \E[S]=\int_1^{L_+}\Leh_\nu^{-1}(z)f_Z(z)\dd z,
\end{equation}
and
\begin{equation}\label{eq:featuresZ2}
  \E\bigl[\log\Cov_{\nu_{S-1}}(X,\log X)\bigr]
  =\int_1^{L_+}\log\Leh_\nu'\bigl(\Leh_\nu^{-1}(z)\bigr)f_Z(z)\dd z .
\end{equation}
For a finitely supported $\mu$, both integrands, which emerge on the right-hand sides of
\eqref{eq:featuresZ} and \eqref{eq:featuresZ2}, have integrable
logarithmic singularities at the endpoints, whereas if $\mu$ has a
density at an extreme, the inverse curve $\Leh_\nu^{-1}$ has a pole
there, and $\E|S|=\infty$ by Theorem~\ref{thm:jeffreys}(iv) and (v)
below.

For two atoms $m<M$ of equal mass, the inverse curve is the logit, which emerged in formula
\eqref{eq:twopointinverse}, and the law is fully explicit. With
the logistic function $\varsigma$ and the logit defined by formulas
\eqref{eq:logistic} and \eqref{eq:logitdef} in
Appendix~\ref{app:laws}, the standardized curve is
$\Leh_\nu(s)=1+(L_+-1)\varsigma(\ell(s-1))$, so that
\begin{equation*}
  S=1+\frac1\ell\logit\Bigl(\frac{Z-1}{L_+-1}\Bigr).
\end{equation*}
Hence, by the density formula \eqref{eq:ll}, $S$ has the
logistic law of
location $1$ and scale $1/\ell$ tilted by the likelihood ratio
$(L_+-1)f_Z(1+(L_+-1)\varsigma)$, which is increasing for $\alpha\le1$, and
the law is exactly logistic at $\alpha=1$, $\beta=0$. The two-point
signal is the simplest signal with a scale crossover. For this
reason, the law of its suddency moment serves as a reference case for
the family. In this case, the quantile function can be
expressed in closed form in terms of the Lambert $W$ function.

\begin{corollary}[Two-point measure]\label{cor:twopoint}
  Let $\mu=\delta_m+\delta_M$ be a two-point measure with equal
  masses and $m<M$. Denote $\ell=\log L_+$, and
  let $Q$ be the quantile function \eqref{eq:Qquantile} of the random
  Lehmer mean. Then, for $0<p<1$,
  \begin{equation}\label{eq:twopointquantile}
    F_S^{-1}(p)=1+\frac1\ell\,\logit\Bigl(\frac{Q(p)-1}{L_+-1}\Bigr),
  \end{equation}
  and the density of $S$ is as follows:
  \begin{equation*}
    f_S(s)=(L_+-1)\,\ell\,\varsigma'\bigl(\ell(s-1)\bigr)\,
    f_Z\bigl(1+(L_+-1)\varsigma(\ell(s-1))\bigr).
  \end{equation*}
\end{corollary}

\begin{proof}
  The Lehmer curve is $\Leh_\nu(s)=1+(L_+-1)\varsigma(\ell(s-1))$ by
  the two-atom formula \eqref{eq:twoatomcurve} with equal masses.
  Hence, by the quantile formula \eqref{eq:quantile},
  $F_S^{-1}=\Leh_\nu^{-1}\circ Q$, which is the composite function
  \eqref{eq:twopointquantile}. Subsequently, the density is determined from formula \eqref{eq:ll} with
  \begin{equation*}
    \Leh_\nu'(s)=(L_+-1)\ell\varsigma'(\ell(s-1)).
  \end{equation*}
\end{proof}

The logarithmic member of the family, which is derived in
Proposition~\ref{prop:limits}(ii) and has the distribution
function $\log\Leh_\nu(s)/\log L_+$,
deserves a theorem of its own. Everything about it is expressed
through the information geometry of the escort family, and it
explains the shape of every member of the family.

Next, let
\begin{equation*}
  I(u)\eqdef K_\mu''(u)=\Var_{\mu_u}(\log X)
\end{equation*}
be the Fisher information of the escort family of the raw signal.

\begin{theorem}[Jeffreys law]
  \label{thm:jeffreys}
  Let $S$ have the Jeffreys law of $\mu$, with distribution
  function \eqref{eq:jeffreysraw}. Then, the following assertions
  hold.
  \begin{enumerate}[label=\textup{(\roman*)},leftmargin=2.2em]
  \item The density is a normalized Jeffreys divergence between
    consecutive escorts, namely,
    \begin{equation}\label{eq:jeffreysdensity}
      f_S(s)=\frac{J(\mu_{s-1},\mu_s)}{\ell_\mu}
      =\frac1{\ell_\mu}\int_{s-1}^{s}I(u)\dd u,
    \end{equation}
    and
    \begin{equation*}
      \int_\R I(u)\dd u=\ell_\mu .
    \end{equation*}
  \item The suddency moment admits the representation
    $S\overset{d}{=}T+U$, where $T$ and $U$ are independent random
    variables, such that $U\sim\mathrm{Uniform}(0,1)$, and $T$ is the \emph{information profile} of
    the signal, namely the random variable whose density and
    distribution function acquire the following forms:
    \begin{equation*}
      f_T(u)=\frac{I(u)}{\ell_\mu}
      \quad\text{and}\quad
      F_T(u)=\frac{K_\mu'(u)-\log m}{\ell_\mu} ,
    \end{equation*}
    respectively.
    Also,
    \begin{equation*}
      f_S(s)=F_T(s)-F_T(s-1)\le1,
    \end{equation*}
    and the stationary points of the density of $S$, among them its
    modes, are located at the points where $I(s)=I(s-1)$. Whenever the
    cumulants of $T$ exist, e.g., for a finitely supported $\mu$, the
    cumulants satisfy $\kappa_j(S)=\kappa_j(T)+B_j/j$, where
    $B_j$ denote the Bernoulli numbers, and $B_1=\tfrac12$. The
    characteristic function of $S$ vanishes at the points $2\pi j$,
    $j\in\mathbb Z\setminus\{0\}$, so the Jeffreys law is not
    infinitely divisible, for every signal.
  \item If $\mu$ has atoms at both extremes with normalized masses
    $p_{\min}=w_m/\mu(\Rpos)$ and $p_{\max}=w_M/\mu(\Rpos)$, then
    \begin{equation*}
      \E[T^{+}]=-\frac{\log p_{\max}}{\ell_\mu}
      \quad\text{and}\quad
      \E[T^{-}]=-\frac{\log p_{\min}}{\ell_\mu},
    \end{equation*}
    and hence
    \begin{equation*}
      \E[S]=\frac12+\frac{\log(p_{\min}/p_{\max})}{\ell_\mu} .
    \end{equation*}
    For a sample of $n$ observations with distinct extremes,
    \begin{equation*}
      \E[S]=\frac12
      \quad\text{and}\quad
      \E|T|=\frac{2\log n}{\ell_\mu},
    \end{equation*}
    irrespective of the interior of the sample. For the
    two-point measure $\mu=\delta_m+\delta_M$, $T$
    has the logistic law with scale $1/\ell_\mu$.
  
  \item If $\mu$ is finitely supported, the upper tail exhibits
    exponential decay with rate $\log(M/M')$. In contrast, if
    $\mu$ has a density $f(x)\sim c(M-x)^{k}$ as $x\uparrow M$,
    with $k>-1$,
    then, as $s\to\infty$,
    \begin{equation}\label{eq:cauchytail}
      1-F_S(s)\sim\frac{k+1}{\ell_\mu s},
    \end{equation}
    and $\E[S^{+}]=\infty$.
  \item Similarly, if $\mu$ is finitely supported, the lower tail
    has exponential asymptotics with rate $\log(m'/m)$, whereas if
    $\mu$ has a density $f(x)\sim c'(x-m)^{k'}$ as $x\downarrow m$,
    with $k'>-1$, then, as $s\to\infty$,
    \begin{equation*}
      F_S(-s)\sim\frac{k'+1}{\ell_\mu s},
    \end{equation*}
    and $\E[S^{-}]=\infty$. For every member of the family, the same dichotomy holds with the
    constants $f_Z(L_+)L_+(k+1)$ and $f_Z(1)(k'+1)$ in place of
    $(k+1)/\ell_\mu$ and $(k'+1)/\ell_\mu$, respectively.
  \end{enumerate}
\end{theorem}

The assertion (ii) provides an explanation of the shape of the law, since
the suddency moment is the Fisher information profile of the escort
family, read as a density, blurred by one unit of suddency. The unit
blur is the passage from the derivative $K_\mu'$ to the unit
increment $\Lambda_\mu$ that organizes the theory of the transform
(see Figure~\ref{fig:2}(b)).
The assertions (iv) and (v) establish the existence of two
qualitatively different types of signals. Specifically, for a measure
$\mu$ with a density with finite contact orders at the extremes, the suddency law has both the upper and
the lower tails of order $1/s$. Therefore, this law does not have
a finite expectation, whereas for a finitely supported measure, in
particular for a sample, Theorem~\ref{thm:tails} stipulates that
both tails have exponential asymptotics.

These two types of behaviour are not exhaustive, since the mixed measures
interpolate between them. Namely, if $\mu$ has an atom of mass $w$ at
$M$ and, in the left neighbourhood of $M$, a density $f(x)\sim c(M-x)^{k}$
with $k>-1$, then Watson's lemma yields that, as $s\to\infty$,
\begin{equation*}
  M-\Leh_\mu(s)\sim\frac{c\,\Gamma(k+2)\,M^{k+2}}{w}\,s^{-(k+2)},
\end{equation*}
so that the upper tail of every member of the family is of order
$s^{-(k+2)}$, and every index of tail behaviour which exceeds one occurs. Also, for
a sample of size $n$ drawn from a compactly supported law with a
density with respect to the Lebesgue measure, both tails are exponential for every $n$, but their rates
$r_\pm$ tend to zero almost surely as $n\to\infty$, in accordance with
the tails of order $1/s$ of the law of the underlying measure.

The assumption of a density with a contact order in assertions (iv)
and (v) can be relaxed. If $\mu$ has no atom at $M$ and
$\mu((M-t,M])$ is regularly varying at $0$ with index $\kappa>0$, then
Karamata's Tauberian theorem (see Bingham, Goldie and
Teugels~\cite{bingham1987}) in place of Watson's lemma gives
\begin{equation*}
  1-F_S(s)\sim\frac{\kappa}{\ell_\mu s},\qquad s\to\infty,
\end{equation*}
with $\kappa=k+1$ in the case of a
density, so that the constant depends on the index only. Together
with the mixed case treated above, this yields the following
classification of the upper tail of the Jeffreys law: an isolated
atom at $M$ produces an exponential tail; an atom at $M$ together with
regularly varying mass of index $\kappa$ below it produces a tail of
order $s^{-(\kappa+1)}$; no atom at $M$ and regularly varying mass of
index $\kappa$ produce the tail $\kappa/(\ell_\mu s)$.

The dichotomy has a consequence for samples from a continuous
population. Let the population law have a compact support and a
density with finite contact orders at the extremes, so that the
Jeffreys law of the population has an infinite mean by assertions (iv)
and (v), whereas the law of every sample has all the moments by
Theorem~\ref{thm:tails}. By Proposition~\ref{prop:cont}, the
distribution functions and the quantiles of the laws of the samples
converge to those of the population law as the sample size $n$ grows,
whereas the moments cannot converge. The identity
$\E|T|=2\log n/\ell_\mu$ of assertion (iii) is an exact instance of
this phenomenon, and simulations indicate that $\E[S]$ grows
logarithmically in $n$ for every member of the family. Thus, for
samples from continuous populations, the moment-type functionals of
the law, among them $\E[S]$, the cumulants and the moment-generating
function, depend on the sample size and on the two extreme spacings
of the sample, whereas the quantile-type functionals, such as the
median and the interquartile range, have population limits.

The limit theorems that follow concern independent copies of
the suddency moment, such as those produced by the sampling
representation \eqref{eq:sampling}. Such copies arise in the Monte
Carlo evaluation of the functionals of the law, in which the integrals
\eqref{eq:featuresZ} and \eqref{eq:featuresZ2} are replaced by averages
over simulated copies of $S$, and the limit theorems below describe
the accuracy of such averages and the behaviour of the largest
simulated value.

\begin{theorem}[Limit theorems]\label{thm:limits}
  Let $S_1,S_2,\dots$ be independent copies of $S$, and denote their
  mean and maximum by $\bar S_n$ and $S_{(n)}$, respectively.
  \begin{enumerate}[label=\textup{(\roman*)},leftmargin=2.2em]
  \item Let the measure $\mu$ have a finite support. Then, as $n\to\infty$,
    \begin{equation*}
      \sqrt n\,(\bar S_n-\E[S])\xrightarrow{d}\xi
    \end{equation*}
    and
    \begin{equation*}
      r_+S_{(n)}-\log(nc_+)\xrightarrow{d}-\log E,
    \end{equation*}
    where $\xi\sim\mathcal N(0,\Var(S))$ and $E\sim\mathrm{Exp}(1)$, so
    that $-\log E$ has the standard Gumbel law.
    Also, the mean $\bar S_n$ obeys Cram\'er's large-deviation principle
    with the rate function that is finite and strictly convex on $\R$.
  \item Let $\mu$ have a density with contact orders $k_\pm$ at the
    extremes, so that by Theorem~\ref{thm:jeffreys}(iv) and (v),
    $1-F_S(s)\sim d_+/s$ and $F_S(-s)\sim d_-/s$ as $s\to\infty$, for some constants
    $d_\pm>0$.
    Then, $S$ belongs to the domain of attraction of a
    particular stable law with index one and skewness
    parameter $(d_+-d_-)/(d_++d_-)$, in the sense that, with the
    centering $b_n=\E[S;|S|\le n]$, which differs from
    $(d_+-d_-)\log n$ by a bounded quantity, $\bar S_n-b_n$
    converges in law to a random variable having the stable law with characteristic function
    \begin{equation}\label{eq:stable1}
      \exp\Bigl\{-\frac\pi2(d_++d_-)|t|-i(d_+-d_-)\,t\log|t|+i\gamma t\Bigr\},
      \qquad t\in\R,
    \end{equation}
    for some location constant $\gamma$. For the
    Jeffreys law with $k_+=k_-=k$, the limit is the Cauchy distribution with
    scale $\pi(k+1)/\ell_\mu$. The maximum possesses the following
    asymptotics as $n\to\infty$:
    \begin{equation*}
      \frac{S_{(n)}}{n}\xrightarrow{d}Y,\qquad\text{where}\quad Y\sim\mathrm{Fr\acute echet}(1,d_+) .
    \end{equation*}
  \end{enumerate}
\end{theorem}

The Gumbel and Fr\'echet laws, which emerge in the theorem above, are the
extreme-value laws of types I and II, respectively; see Appendix~\ref{app:laws} for their
definitions, as well as Gnedenko~\cite{gnedenko1943}, David and Nagaraja~\cite{david2003} or
Resnick~\cite{resnick2007} for more detail. Note in passing that
there is a borderline
case of power tails with index two, in which the sums are attracted
to the normal law with norming of the order $(n\log n)^{1/2}$ (compare
to Section 2.2 of Vinogradov~\cite{vinogradov1994}).

\section{Applications to EEG analysis}\label{sec:estimation}

Recall that the Lehmer--Lambert distribution of Definition~\ref{def:ll} is a
representation of a signal, rather than a model of the mechanism that
produced it. The signal is represented by the measure $\mu$, and the suddency moment
$S$ is never observed, so the parameters $\alpha$ and $\beta$ cannot
be estimated from a signal by the method of maximum likelihood.
Instead, they are to be chosen by the analyst, in the same way as the
order of a norm or the exponent of a power mean is chosen. The
Jeffreys law and the canonical Omega law of
Proposition~\ref{prop:limits} are just the two parameter-free choices.
Moreover, by Proposition~\ref{prop:limits}(iv), the parameters act on
the law mainly through the sum $\lambda$ of formula
\eqref{eq:lambdaa}, so that one of them may be fixed.

A potentially important application of the Lehmer--Lambert
law lies in the analysis of nonstationary
signals, and we illustrate it by studying electroencephalograms
(EEGs) of patients with major depressive disorder (MDD), which is the most
common form of clinical depression, and of healthy controls. It
is well known that EEGs alternate between quiet stretches and outbursts,
and the outbursts differ from the background in how the energy is
spread across scales and in how isolated the largest excursions
are. These properties, which, rather than mean levels, are the
electrophysiological markers of depression, have been sought
in regional band powers, hemispheric asymmetries and nonlinear
features (see~\cite{henriques1991,heller1993,mumtaz2017,delatorre2017}
for more detail).
It is relevant that the modes of the Lehmer--Lambert law lie at the scale
crossovers, whereas its tail asymptotics describe how isolated
the extremes are, i.e., how far the largest and the smallest
amplitudes stand from the rest of the signal on the logarithmic
scale.

The recordings come from the public dataset of
Mumtaz~\cite{mumtaz2016}, which contains data on $34$ patients with MDD
as well as on $30$ healthy controls (see Mumtaz et
al.~\cite{mumtaz2017} for a description of the dataset), and the
measurements were made during the task
condition of the dataset,
with $19$ scalp channels of the $10$--$20$ system sampled at $256$
Hz for about ten minutes. Each channel was band-pass filtered
between $0.5$ and $45$ Hz, without other artefact rejection, and the
positive signal of a channel is the root-mean-square amplitude of
the half-second epochs, about $1200$ values per channel. This
windowed amplitude is bounded away from zero, and its extremes are
the arithmetic averages rather than single samples.

Such a choice matters, because by
Proposition~\ref{prop:invariance} the law depends on a signal
through its log-profile, which is anchored at the two extremes
(see Remark~\ref{rem:map}),
whereas on the raw samples the minimum is set by the quantization
step and the maximum is determined by isolated artefacts. Each channel has its own
standardized curve, law and features. The parameters are fixed at
$(\alpha,\beta,L_+)=(\tfrac12,2,e)$.

\begin{figure}[p]
  \centering
  \includegraphics[width=.72\textwidth]{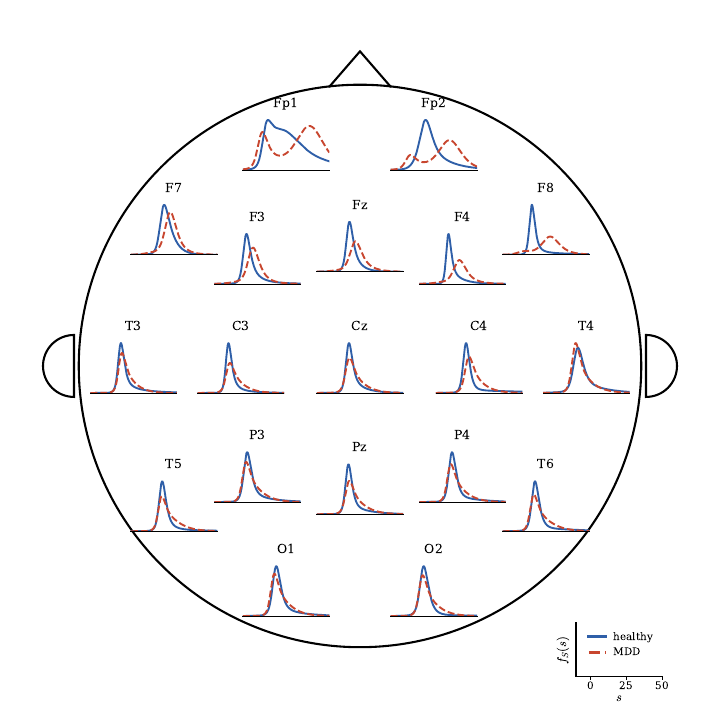}\\[2pt]
  {\small (a)}\\[8pt]
  \includegraphics[width=\textwidth]{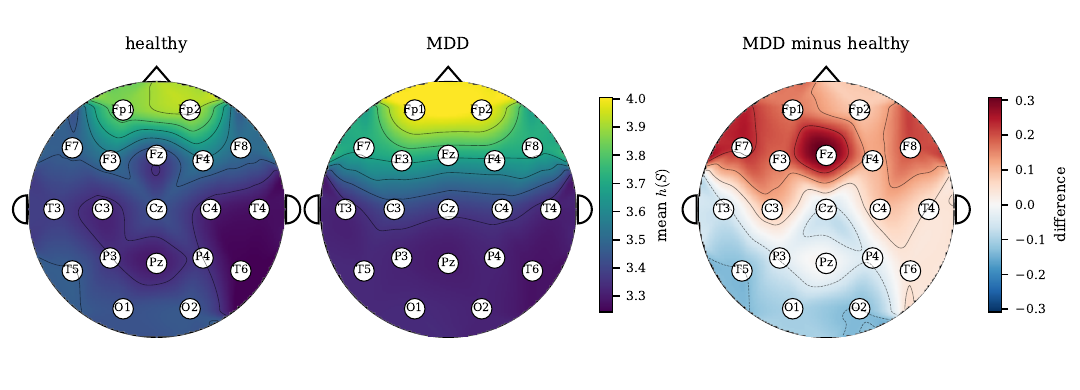}\\[2pt]
  {\small (b)}
  \caption{(a) Lehmer--Lambert densities $\LL(\tfrac12,2)$ at
    $L_+=e$ of the half-second amplitudes of the $19$ channels of a
    healthy subject (solid) and of a patient with major depressive
    disorder (dashed).
    (b) Entropy $h(S)$ of the same law averaged
    over the healthy subjects and over the MDD patients, and the
    difference of the two averages.}
  \label{fig:3}
\end{figure}

Figure~\ref{fig:3}(a) delineates a sharp contrast between the nineteen densities of one healthy
subject and those of one MDD patient on the layout of the electrode cap. The
laws are unimodal, except at
Fp1 and Fp2 of the MDD patient, where they are
bimodal with one mode at low suddency and the other one at high
suddency (here and below, a law is termed bimodal if its density
has two local maxima, whose heights are not necessarily equal). Over the
frontal electrodes, the law of the MDD patient is a broader one,
with its mode located at a higher suddency as compared to that of the
healthy subject, whereas over
the central, parietal, temporal and occipital electrodes, the two laws
nearly coincide. By the entropy identity \eqref{eq:entropy}, a broader law
is determined by a signal whose tilted ensembles are more log-dispersed, that is,
whose amplitudes occupy more scales and cross from one scale to the
next more gradually, and the entropy of the MDD patient averaged over
the frontal electrodes exceeds that of the healthy subject,
whereas the two posterior averages nearly coincide.

The
bimodal laws at the prefrontal electrodes deserve a comment, since
bimodality is the feature of the law that has no counterpart among
the usual EEG descriptors. We stress that at Fp1 and Fp2 the law of the
MDD patient is bimodal, whereas that of the healthy control is
unimodal, so that the two subjects differ there by a qualitative
feature of the law and not merely by the location or the width of a
single peak. By Theorem~\ref{thm:shape}(ii), a mode of the law lies
in a concave part of the Lehmer curve, i.e., beyond an order at
which the tilted
signal crosses from one amplitude scale to the next, so two modes
separated by a gap are consistent with two crossovers, one at low suddency,
where the escort leaves the background amplitudes, and one at high
suddency, where it reaches the largest excursions, with a stretch
of orders in between over which the tilted ensemble sits on an
intermediate scale. The measurements at Fp1 and Fp2 reveal
that the largest excursions are
ocular and muscular as well as cortical, and the law reads their
separation from the background directly, without a threshold and
without a choice of frequency band.

Figure~\ref{fig:3}(b) carries a comparison of the differential
entropies of the two groups. The entropy $h(S)$ of the law was
computed exactly by the quadrature \eqref{eq:featuresZ2} for every
channel of every subject, and the figure shows, on the scalp, its
average over the healthy subjects, its average over the MDD patients
and the difference of the two averages. The average is higher for the MDD patients at every frontal
electrode, most markedly at F7, Fz and F8, and the difference
decreases over the central electrodes and vanishes over the
occipital and posterior temporal electrodes. Hence, the entropy
averaged over the seven frontal electrodes Fp1, Fp2, F7, F3, Fz, F4
and F8 is higher for the MDD patients, whereas the averages over the
seven posterior electrodes P3, Pz, P4, O1, O2, T5 and T6 nearly
coincide for two groups.

In terms of the diagnosis of MDD, the
entropy $h(S)$ of a channel is a scalar feature that requires no
normalization, since it is invariant under the gain and the
calibration of the amplifier. Hence, the frontal entropies, taken
individually or averaged, can enter a classifier of the two groups
alongside the band powers and the asymmetry indices used by Mumtaz et
al.~\cite{mumtaz2017}. The group-level difference reported here is a
first indication of their discriminative power. However, its assessment at
the level of individual subjects requires a more thorough cross-validated
classification study, which lies beyond the scope of the present
paper.

The frontal pattern is qualitatively in line with the electrophysiological
literature on the diagnosis of depression, which locates its best established
markers over the frontal region. Henriques and
Davidson~\cite{henriques1991} described a frontal alpha asymmetry,
a relative reduction of left frontal activity read from the power in
the alpha band, and the analysis of the present dataset by Mumtaz
et al.~\cite{mumtaz2017} rests on regional band powers and alpha
asymmetry, from which a classifier of the two groups is
built. The model of Heller~\cite{heller1993} adds a reduced
activity of the right parietotemporal region, but the entropy of the
law shows no posterior difference and no reliable left--right
asymmetry.

The irregularity of the EEG, measured by entropy
rates, fractal dimensions and Lempel--Ziv complexity, is reported to
be elevated in depression over large cortical
areas (see~\cite{li2008,delatorre2017}), and the higher frontal entropy
found in this paper points in the same direction. These two kinds of
entropy are nevertheless different quantities, since $h(S)$
measures not a temporal irregularity, but rather the number of
amplitude scales that the tilted signal passes through, and it
is computed from the amplitudes of a channel without a reference to
their order in time. Therefore, it is invariant under any permutation
of the epochs and under any change of gain or of the power-law
calibration of the amplifier. These invariances are what makes the
law comparable across channels, subjects and recording sessions
without normalization, and they justify our approach of having
the maps of Figure~\ref{fig:3}(b) to be read at the group level.

\section{Concluding remarks}\label{sec:conclusion}

This paper introduces the Lehmer--Mellin--Lambert transform,
for which a positive signal is turned into a probability law on the real line
by applying the composition of the Mellin transform, the Lehmer
ratio of its values at consecutive arguments and a map whose inverse is
expressed in terms of the
Lambert $W$ function. Also, we have developed the theory of the
resulting probability law, which we termed the Lehmer--Lambert distribution. The construction
rests on the Lehmer transform of the signal, whose logarithm is the
unit increment of the free energy of an exponentially tilted
ensemble, and on a standardization of the signal that places the
whole family of laws on one sample space. The closing map is itself
the Lehmer curve of the product of independent exponential and lognormal factors,
so that the distribution function is the composition of two Lehmer
curves, whereas the parameters are determined by the number of the
factors and by their
lognormal variance.

The Lehmer--Lambert probability law is explicit. Thus, its distribution and density
functions are all established in closed form. Its quantile function is expressed
in terms of the Lambert $W$ function, and the Lehmer--Lambert
distribution depends on the signal only
through the log-profile which it determines. Its tail asymptotics and the domain of
its moment-generating function are determined in terms of the two extreme
logarithmic gaps of a sample, and its entropy is the mean
logarithmic dispersion of the signal under tilting.

Several open problems remain. The first one is to determine which signals and
parameters give exactly one mode per concavity episode of the curve.
Another one is to determine which members of the family, if any, are infinitely divisible.
A third open problem concerns the properties of the tilted logistic laws generated by the two-point member of the family.

Two
directions appear to be the most promising. The first one is the
inversion of the Lehmer--Mellin--Lambert transform, which is
injective on log-profiles and is inverted explicitly on finitely
supported measures in Remark~\ref{rem:map}, through a characterization of its range,
namely of the increasing analytic functions on a bounded interval
that are Lehmer curves. The second one is the composition principle with
other reference laws. The Lehmer curve of a product of independent
gamma and lognormal factors is a polynomial, which corresponds to
the gamma factors, multiplied by an
exponential function, which corresponds to the lognormal factors,
and such curves are admissible closing maps. The
resulting laws retain the structure of the present family, but their
quantile functions require the inversion of a polynomial-exponential
curve, which lies beyond the scope of the Lambert $W$ function and
might require the use of its generalizations.

\bmhead{Acknowledgements}
VVV appreciates hospitality of the Fields
Institute and York University.

\bmhead{Disclosure statement}
The authors report that there are no competing interests to declare.

\bmhead{Funding}
This research received no funding.

\bmhead{Data availability statement}
No new data were generated in this work. The EEG
recordings are available from the public dataset of
Mumtaz~\cite{mumtaz2016}.

\bibliographystyle{tfnlm}
\bibliography{refs}

\appendix
\section{Technical proofs}\label{app:proofs}

Throughout this appendix,
$a=1/\alpha$, as in formula \eqref{eq:aEk}, so that
\begin{equation}\label{eq:Gprime}
  G(z)=z^{a}e^{\beta z}
  \quad\text{and}\quad
  G'(z)=\Bigl(\frac az+\beta\Bigr)G(z).
\end{equation}

\begin{proof}[Proof of Theorem~\ref{thm:master} (Basic identities)]
  Let $\supp\mu\subset[m,M]\subset\Rpos$. Then, for every complex $s$
  and every integer $k\ge0$,
  \begin{equation*}
    \bigl|x^{s}\log^{k}x\bigr|
    \le\max\bigl(m^{\operatorname{Re}s},M^{\operatorname{Re}s}\bigr)\max\bigl(|\log m|,|\log M|\bigr)^{k},
    \qquad m\le x\le M,
  \end{equation*}
  a bound that is uniform in $s$ on compact sets and
  $\mu$-integrable. Hence, $Z_\mu$ is finite and entire, differentiation
  under the integral sign is valid to all orders, and $K_\mu=\log Z_\mu$
  is real-analytic on $\R$. Differentiating gives
  \begin{equation}\label{eq:Kprimeproof}
    K_\mu'(u)=\frac{Z_\mu'(u)}{Z_\mu(u)}
    =\frac{1}{Z_\mu(u)}\int_{\Rpos}x^{u}\log x\dd\mu(x)=\E_{\mu_u}[\log X],
  \end{equation}
  \begin{equation*}
    K_\mu''(u)=\E_{\mu_u}[\log^{2}X]-K_\mu'(u)^{2}=\Var_{\mu_u}(\log X),
  \end{equation*}
  which coincide with the relations \eqref{eq:Kderiv};
  the variance is positive since $\mu$ is not a point mass, so $K_\mu$
  is strictly convex. By definition of the escort measure,
  \begin{equation}\label{eq:escortmeanproof}
    \E_{\mu_{s-1}}[X]=\frac{1}{Z_\mu(s-1)}\int_{\Rpos}x\cdot x^{s-1}\dd\mu(x)
    =\frac{Z_\mu(s)}{Z_\mu(s-1)}=\Leh_\mu(s)=e^{K_\mu(s)-K_\mu(s-1)},
  \end{equation}
  the rightmost expression in \eqref{eq:escortmeanproof}
  coinciding with the basic identity \eqref{eq:master}. A subsequent
  differentiation yields
  \begin{equation*}
    \Leh_\mu'(s)=\Leh_\mu(s)\bigl[K_\mu'(s)-K_\mu'(s-1)\bigr].
  \end{equation*}

  For
  the covariance form, let $h$ be a bounded Borel function on $[m,M]$.
  Setting $\E_{\mu_u}[h]=\int hx^{u}\dd\mu/Z_\mu(u)$ and differentiating under the
  integral sign establishes the following covariance rule:
  \begin{equation*}
    \frac{\dd}{\dd u}\E_{\mu_u}[h]
    =\frac{\int h\,x^{u}\log x\dd\mu}{Z_\mu(u)}
    -\E_{\mu_u}[h]\,K_\mu'(u)=\Cov_{\mu_u}(h,\log X),
  \end{equation*}
  and setting $h=X$ at $u=s-1$ produces the covariance identity
  \eqref{eq:covid}. The covariance is positive because $X$ is a
  strictly increasing function of $\log X$, so that the two variables
  are comonotone and Chebyshev's association inequality applies, i.e.,
  the inequality $\E[fg]\ge\E[f]\E[g]$ for comonotone functions $f$ and
  $g$ (see Section~2.17 of Hardy, Littlewood and
  P\'olya~\cite{hardy1952}), which should not be confused with
  Chebyshev's inequality for tail probabilities. The equality holds
  only when $\log X$ is escort-almost surely constant, that
  is, only for a point mass.

  For the Jeffreys identity, the escort
  densities satisfy
  \begin{equation*}
    \frac{\dd\mu_{u}}{\dd\mu_{v}}=x^{u-v}\,\frac{Z_\mu(v)}{Z_\mu(u)},
  \end{equation*}
  so
  that, by relation \eqref{eq:Kprimeproof},
  \begin{equation*}
    \KL(\mu_{u}\|\mu_{v})=(u-v)K_\mu'(u)-K_\mu(u)+K_\mu(v).
  \end{equation*}
  Adding the cases $(u,v)=(s-1,s)$ and $(u,v)=(s,s-1)$ cancels
  the free-energy terms and leaves
  \begin{equation*}
    J(\mu_{s-1},\mu_s)=K_\mu'(s)-K_\mu'(s-1)
    =\int_{s-1}^{s}K_\mu''(u)\dd u=\Lambda_\mu'(s),
  \end{equation*}
  which coincides with the identity \eqref{eq:jeffreysslope}. Finally, the
  Gr\"uss inequality
  \begin{equation*}
    |\Cov(f,g)|\le\tfrac14(\sup f-\inf f)(\sup g-\inf g)
  \end{equation*}
  for bounded $f,g$, applied under $\mu_{s-1}$ to $f\eqdef X\in[m,M]$ and
  $g\eqdef\log X\in[\log m,\log M]$, stipulates the bound \eqref{eq:gruss}.
\end{proof}

\begin{proof}[Proof of Theorem~\ref{thm:statgen} (Shape of the curve)]\leavevmode

  \noindent(i) Strict monotonicity and real-analyticity of $\Leh_\mu$ are
  established in Theorem~\ref{thm:master}. For the upper endpoint, fix
  $\varepsilon\in(0,M-m)$ and put $A\eqdef(M-\varepsilon,M]$, so that
  $\mu(A)>0$ because $M<\infty$ is the supremum of the support. For $u>0$,
  \begin{equation*}
    \frac{\mu_u(A^{c})}{\mu_u(A)}
    =\frac{\int_{A^{c}}x^{u}\dd\mu}{\int_{A}x^{u}\dd\mu}
    \le\frac{(M-\varepsilon)^{u}\,\mu(\Rpos)}
    {(M-\varepsilon/2)^{u}\,\mu\bigl((M-\varepsilon/2,M]\bigr)}
    \longrightarrow0,\qquad u\to\infty,
  \end{equation*}
  so $\mu_u(A)\to1$ and, since $\log X\le\log M$, we ascertain that
  \begin{equation*}
    \log(M-\varepsilon)\le\liminf_{u\to\infty}K_\mu'(u)
    \le\limsup_{u\to\infty}K_\mu'(u)\le\log M .
  \end{equation*}
  As $\varepsilon>0$ is arbitrary, $K_\mu'(u)\to\log M$, and
  $\Lambda_\mu(s)=\int_{s-1}^{s}K_\mu'(u)\dd u\to\log M$ as
  $s\to\infty$. The same argument with $A=[m,m+\varepsilon)$ and
  $u\to-\infty$, where the ratio is bounded by
  \begin{equation*}
    \Bigl(\frac{m+\varepsilon}{m+\varepsilon/2}\Bigr)^{u}\frac{\mu(\Rpos)}{\mu([m,m+\varepsilon/2))}\longrightarrow0,
  \end{equation*}
  stipulates that $\Leh_\mu(s)\to m$ as $s\to-\infty$. A strictly increasing
  continuous function with these limits is then a bijection onto the
  open interval $(m,M)$. The values at $s=0,1,2$ are
  \begin{equation*}
    \Leh_\mu(0)=\frac{\mu(\Rpos)}{\int x^{-1}\dd\mu},\qquad \Leh_\mu(1)=\frac{\int x\dd\mu}{\mu(\Rpos)}\qquad\text{and}\qquad \Leh_\mu(2)=\frac{\int x^{2}\dd\mu}{\int x\dd\mu},
  \end{equation*}
  the harmonic, arithmetic and
  contraharmonic means, respectively.

  \noindent(ii) For the geometric rate, let $y_1<\dots<y_k=M$
  be the atoms, with masses $w_1,\dots,w_k$, which stipulates that $y_{k-1}=M'$ and
  $w_{k-1}=w_{M'}$, and let
  \begin{equation*}
    N(s)\eqdef\sum_{i=1}^{k}w_i\Bigl(\frac{y_i}{M}\Bigr)^{s}
    =w_k+w_{k-1}\Bigl(\frac{M'}{M}\Bigr)^{s}+\dots,
  \end{equation*}
  where the omitted terms are of order $O((y_{k-2}/M)^{s})$. Then
  $\Leh_\mu(s)=MN(s)/N(s-1)$ and
  \begin{equation*}
    M-\Leh_\mu(s)=M\,\frac{N(s-1)-N(s)}{N(s-1)}
    \sim M\,\frac{w_{k-1}}{w_k}\Bigl(1-\frac{M'}{M}\Bigr)\Bigl(\frac{M'}{M}\Bigr)^{s-1},
    \qquad s\to\infty,
  \end{equation*}
  since $N(s-1)\to w_k$. This is the rate \eqref{eq:georate}, and
  the rate \eqref{eq:georatemin} is established by following along
  the same lines with the
  atoms ordered starting from the minimum and $s\to-\infty$.
\end{proof}

\begin{proof}[Proof of Theorem~\ref{thm:calculus} (Calculus of Lehmer transform)]\leavevmode

  \noindent(i) We have that
  \begin{equation*}
    \int_{\Rpos}(\lambda x)^{s}\dd\mu(x)=\lambda^{s}Z_\mu(s),
  \end{equation*}
  and in the
  ratio at consecutive orders the factors contribute
  $\lambda^{s}/\lambda^{s-1}=\lambda$.

  \noindent(ii) The image of $\mu$ under $x\mapsto x^{r}$ has
  the partition function, which emerges in the following formula:
  \begin{equation*}
    \int_{\Rpos}x^{rs}\dd\mu(x)=Z_\mu(rs).
  \end{equation*}

  \noindent(iii) The function $(x,y)\mapsto(xy)^{s}$, which is the
  integrand below, is
  nonnegative and multiplicative. Hence, Tonelli's theorem implies that
  \begin{equation*}
    Z_{\mu\boxtimes\rho}(s)=\int_{\Rpos}\!\int_{\Rpos}(xy)^{s}\dd\mu(x)\dd\rho(y)=Z_\mu(s)Z_\rho(s),
  \end{equation*}
  with both sides being finite or infinite together, and the ratio at
  consecutive orders gives \eqref{eq:character}. If $\mu$ is a
  probability law under which $\log X$ is infinitely divisible, then
  for every $t>0$ the law of $\log X$ has a $t$-th convolution power,
  and $\mu^{\boxtimes t}$ is its image under the exponential map. On
  the region where the moment-generating function of $\log X$ is
  finite (we refer to Steutel and van Harn~\cite{steutel2004} for the
  determination of this region), the moment-generating function of
  the $t$-th convolution power is the $t$-th power of that of $\log
  X$. Hence, $Z_{\mu^{\boxtimes t}}=Z_\mu^{\,t}$, and the ratio at
  consecutive orders gives \eqref{eq:power}.

  \noindent(iv) For the exponential law with mean $\theta$,
  \begin{equation*}
    Z_\mu(s)=\theta^{s}\Gamma(s+1),\qquad s>-1.
  \end{equation*}
  Since
  $\Gamma(s+1)/\Gamma(s)=s$ for $s>0$, we get that
  $\Leh_\mu(s)=\theta s$. For the lognormal law,
  \begin{equation*}
    Z_\mu(s)=\exp\Bigl(m_0s+\frac{\sigma^{2}s^{2}}{2}\Bigr),\qquad s\in\R,
  \end{equation*}
  and the difference of the
  exponents at $s$ and $s-1$ is $m_0+\sigma^{2}(s-\tfrac12)$.
\end{proof}

\begin{proof}[Proof of Theorem~\ref{thm:origin} (Composition of two curves)]\leavevmode

  \noindent(i) By Theorem~\ref{thm:calculus}(iii),(iv),
  \begin{equation*}
    \Leh_{ER}=\Leh_E\Leh_R,\qquad \Leh_E(s)=s\qquad\text{and}\qquad \Leh_R(s)=e^{m_0+\sigma^{2}(s-1/2)},
  \end{equation*}
  where $m_0=\sigma^{2}/2$ is the mean of $\log R$.
  Hence, $\Leh_\rho(s)=\Leh_{ER}(s)=se^{\sigma^{2}s}$, which is the
  curve in \eqref{eq:rhocurve}. To solve the equation
  $se^{\sigma^{2}s}=t$ for $s$, we rewrite it as
  \begin{equation*}
    (\sigma^{2}s)\,e^{\sigma^{2}s}=\sigma^{2}t.
  \end{equation*}
  Since $\sigma^{2}s>0$, and in view of the fact that the principal branch $W_0$ is
  the only real branch of the Lambert $W$ function that takes
  nonnegative values, the solution is $\sigma^{2}s=W_0(\sigma^{2}t)$,
  which gives the inverse in \eqref{eq:rhocurve}.

  \noindent(ii) The random variable $\log E$ is a reflected Gumbel variable, which is
  infinitely divisible by the classical results of Steutel and van
  Harn~\cite{steutel2004}, and $\log R$ is
  Gaussian. Hence, $\log(ER)$ is infinitely divisible, and the
  convolution powers define $\rho_t$ with $Z_{\rho_t}=Z_\rho^{\,t}$ by
  Theorem~\ref{thm:calculus}(iii).
  Hence, $\Leh_{\rho_t}=\Leh_\rho^{\,t}$.

  \noindent(iii) We have that
  \begin{equation*}
    \Leh_\rho(z)^{t}=z^{t}e^{t\sigma^{2}z}=z^{1/\alpha}e^{\beta z}
  \end{equation*}
  for $t=1/\alpha$ and $t\sigma^{2}=\beta$, so that $G=\Leh_{\rho_t}$, and the distribution
  function \eqref{eq:llF} takes on the form \eqref{eq:composition}.

  \noindent(iv) We
  have that $F_S(S)$ is uniformly distributed on $(0,1)$. Hence,
  \begin{equation*}
    V\eqdef G\bigl(\Leh_\nu(S)\bigr)=\frac{F_S(S)}{C}+e^{\beta}
  \end{equation*}
  is uniformly distributed on
  $(G(1),G(L_+))=(\Leh_{\rho_t}(1),\Leh_{\rho_t}(L_+))$, and $S=\Leh_\nu^{-1}(G^{-1}(V))$.
  Since the law of $\Leh_\nu^{-1}(G^{-1}(V))$ depends on $V$ only through
  its law, the assertion follows.
\end{proof}

\begin{proof}[Proof of Theorem~\ref{thm:basic} (Density and quantiles)]\leavevmode

  \noindent(i) By formula \eqref{eq:Gprime}, $G'>0$ on $(1,L_+)$. Thus, the distribution
  function $C(G-e^{\beta})$ of $Z$ has density $CG'$, which coincides
  with the density \eqref{eq:lgdensity}.

  \noindent(ii) By the chain rule,
  \begin{equation*}
    f_S(s)=f_Z\bigl(\Leh_\nu(s)\bigr)\Leh_\nu'(s),
  \end{equation*}
  and the representation \eqref{eq:covid} stipulates
  that $\Leh_\nu'(s)$ coincides with the escort covariance.

  \noindent(iii) Set
  $F_S(s)=p$ and $z=\Leh_\nu(s)$. Then, $G(z)=p/C+e^{\beta}$, i.e.,
  \begin{equation*}
    z^{a}e^{\beta z}=\frac pC+e^{\beta}.
  \end{equation*}
  Raising both sides to the power $\alpha$ and multiplying by $\alpha\beta$,
  we get that
  \begin{equation*}
    (\alpha\beta z)\,e^{\alpha\beta z}=\alpha\beta\bigl(p/C+e^{\beta}\bigr)^{\alpha}.
  \end{equation*}
  Since $\alpha\beta z>0$, the solution of this equation is given
  by the principal branch $W_0$, namely,
  \begin{equation*}
    \alpha\beta z=W_0\Bigl(\alpha\beta\Bigl(\frac pC+e^{\beta}\Bigr)^{\alpha}\Bigr),
  \end{equation*}
  which coincides with formula \eqref{eq:Qquantile}. For $\beta=0$, the equation
  $z^{a}=p/C+1$ is solved directly.

  \noindent(iv) It is clear that $G(Z)=F_S(S)/C+e^{\beta}$ is an affine image
  of the uniform random variable $F_S(S)$. The converse coincides with
  part (iii) at $p=U$.

  \noindent(v) This follows immediately from the fact that
  \begin{equation*}
    1-F_S(s)=C\bigl(G(L_+)-G(\Leh_\nu(s))\bigr),\qquad s\in\R.
  \end{equation*}
\end{proof}

\begin{lemma}[Rigidity]\label{lem:rigidity}
  Let $\nu$ and $\tilde\nu$ be finite positive measures with
  compact support in $\Rpos$, and assume that $\nu$ is not a point mass. If
  $\Leh_\nu=\Leh_{\tilde\nu}$ on $\R$,
  then $\tilde\nu=c\nu$ for a constant $c>0$.
\end{lemma}

\begin{proof}
  Since $\tilde\nu$ is compactly supported, the assertion follows
  directly from the Hausdorff moment problem (see, e.g., Chapter~VII of
  Feller~\cite{feller1971}). Indeed, the equality of the two curves
  implies that the normalized measures $\nu/\nu(\Rpos)$ and
  $\tilde\nu/\tilde\nu(\Rpos)$ have the same moments
  \begin{equation*}
    \frac{Z_\nu(j)}{Z_\nu(0)}=\prod_{i=1}^{j}\Leh_\nu(i)
    =\prod_{i=1}^{j}\Leh_{\tilde\nu}(i)=\frac{Z_{\tilde\nu}(j)}{Z_{\tilde\nu}(0)},
    \qquad j\ge0,
  \end{equation*}
  and the moments determine a
  compactly supported probability measure. The following argument
  uses only the finiteness of $Z_{\tilde\nu}$ on $\R$, and hence it
  applies also when $\tilde\nu$ is not compactly supported.
  Let $m\eqdef\min\supp\nu$, and $M\eqdef\max\supp\nu$. Define
  $p\eqdef Z_{\tilde\nu}/Z_\nu$, which is positive and real-analytic on
  $\R$, since both partition functions are entire and $Z_\nu>0$ on
  $\R$. The equality of the two transforms means that
  \begin{equation*}
    \frac{Z_{\tilde\nu}(s)}{Z_{\tilde\nu}(s-1)}=\frac{Z_\nu(s)}{Z_\nu(s-1)},\qquad s\in\R,
  \end{equation*}
  which
  coincides with
  $p(s)=p(s-1)$. Hence, $p$ is $1$-periodic, and so is
  $q\eqdef\log p=K_{\tilde\nu}-K_\nu$. Both free energies are convex,
  in view of the fact that their second derivatives are escort variances by
  Theorem~\ref{thm:master}. Hence,
  $q''=K_{\tilde\nu}''-K_\nu''\ge-K_\nu''$ on $\R$. Moreover,
  $K_\nu''(u)=\Var_{\nu_u}(\log X)\to0$ as $u\to\infty$. Indeed, for
  $\varepsilon\in(0,M-m)$ and $A=(M-\varepsilon,M]$, the proof of
  Theorem~\ref{thm:statgen}(i) implies that $\nu_u(A^{c})\to0$, whence
  \begin{equation*}
    \Var_{\nu_u}(\log X)\le\E_{\nu_u}\bigl[(\log X-\log M)^{2}\bigr]
    \le\Bigl(\log\frac{M}{M-\varepsilon}\Bigr)^{2}
    +\Bigl(\log\frac Mm\Bigr)^{2}\nu_u(A^{c}),
  \end{equation*}
  whose limit superior is at most $(\log(M/(M-\varepsilon)))^{2}$,
  and $\varepsilon$ is arbitrary.

  Now, fix $s\in\R$. By
  periodicity, $q''(s)=q''(s+n)\ge-K_\nu''(s+n)$ for every integer
  $n\ge1$, and letting $n\to\infty$ yields $q''(s)\ge0$. Thus, $q$ is
  convex on $\R$ and periodic, but a convex periodic function is
  constant. Therefore,
  $Z_{\tilde\nu}=cZ_\nu$ on $\R$ with $c=p>0$, and by analytic
  continuation onto $\C$. Fix a real $\sigma$. Then, the function
  \begin{equation*}
    \tau\longmapsto\frac{Z_\nu(\sigma+i\tau)}{Z_\nu(\sigma)}
  \end{equation*}
  is the characteristic
  function of $\log X$ under the escort $\nu_\sigma$, and likewise for
  $\tilde\nu$, so the two escorts coincide, that is,
  $x^{\sigma}\dd\tilde\nu=c\,x^{\sigma}\dd\nu$. Hence, $\tilde\nu=c\nu$.
\end{proof}

\begin{proof}[Proof of Proposition~\ref{prop:invariance} (Invariance)]
  The power map is the composition of $x\mapsto x/m$ and
  $y\mapsto y^{\tau}$. By Theorem~\ref{thm:calculus}(i),(ii),
  \begin{equation*}
    Z_\nu(s)=m^{-\tau s}Z_\mu(\tau s).
  \end{equation*}
  Since
  \begin{equation*}
    (x/m)^{\tau s}=\exp\bigl(\tau s\ell_\mu\theta(x)\bigr)=e^{\ell s\theta(x)},
  \end{equation*}
  we get that
  \begin{equation*}
    Z_\nu(s)=\mu(\Rpos)\int_0^1e^{\ell s\theta}\dd\pi(\theta).
  \end{equation*}
  The logarithm of the ratio at consecutive orders coincides with
  representation \eqref{eq:profilecurve}, the total mass cancelling out, and
  $y_i=(x_i/m)^{\tau}=L_+^{\theta_i}$. The map $x\mapsto cx^{r}$ transforms
  $\log x$ into $\log c+r\log x$ and leaves $\theta$ unchanged.

  Conversely, two measures which have the same log-profile are related by
  such a map, since the profile determines $\mu/\mu(\Rpos)$ up to the
  affine map of the logarithmic scale sending $[\log m,\log M]$ onto
  $[0,1]$. For the converse statement, the distribution function
  $F_S$ determines the curve
  \begin{equation*}
    \Leh_\nu=G^{-1}\Bigl(\frac{F_S}{C}+e^{\beta}\Bigr)
  \end{equation*}
  on
  $\R$, since $G$ is a bijection of $[1,L_+]$ onto $[e^{\beta},G(L_+)]$.
  By Lemma~\ref{lem:rigidity}, the curve determines $\nu$ up to a
  positive constant, so the measure $\nu/\nu(\Rpos)$
  is determined, and it is the image of the log-profile $\pi$ under
  the injective map $\theta\mapsto L_+^{\theta}$. Hence, $\pi$ is
  determined.

  The reflection sends $\theta$ to $1-\theta$ and the
  standardized atoms to $L_+/y_i$. So,
  \begin{equation*}
    Z_{\check\nu}(s)=L_+^{s}Z_\nu(-s),
  \end{equation*}
  and
  \begin{equation*}
    \Leh_{\check\nu}(s)=\frac{L_+Z_\nu(-s)}{Z_\nu(1-s)}=\frac{L_+}{\Leh_\nu(1-s)} .
  \end{equation*}
\end{proof}

\begin{proof}[Proof of Proposition~\ref{prop:cont} (Continuity)]
  Let $m_n$ and $M_n$ denote the extremes of $\mu_n$, let $\nu_n$ be
  the standardization of $\mu_n$ at the level $L_+$, and let $K$ be the
  common compact set. Then,
  \begin{equation*}
    \tau_n\eqdef\frac{\ell}{\log(M_n/m_n)}\longrightarrow\tau
    \qquad\text{as } n\to\infty.
  \end{equation*}
  Fix $s\in\R$, and consider the functions
  \begin{equation*}
    g_n(x)\eqdef\Bigl(\frac{x}{m_n}\Bigr)^{\tau_ns}
    \qquad\text{and}\qquad
    g(x)\eqdef\Bigl(\frac{x}{m}\Bigr)^{\tau s},
    \qquad x\in K.
  \end{equation*}
  The functions $g_n$ converge to $g$ uniformly on $K$, and
  $\mu_n(K)\to\mu(K)$ by the weak convergence. Hence,
  \begin{equation*}
    \Bigl|\int g_n\dd\mu_n-\int g\dd\mu\Bigr|
    \le\sup_K|g_n-g|\,\mu_n(K)+\Bigl|\int g\dd\mu_n-\int g\dd\mu\Bigr|
    \longrightarrow0,
  \end{equation*}
  i.e., $Z_{\nu_n}(s)\to Z_\nu(s)>0$. Therefore,
  $\Leh_{\nu_n}(s)\to\Leh_\nu(s)$, and $F_S^{(n)}(s)\to F_S(s)$ by the
  continuity of $G$. Since $F_S$ is continuous, the pointwise
  convergence of distribution functions is uniform on $\R$ by P\'olya's
  theorem. The convergence of the quantiles follows, since $F_S$ is
  continuous and strictly increasing. Finally, for an i.i.d.\ sample
  from a compactly supported law, the empirical measures converge
  weakly and the sample extremes converge to the extremes of the
  support, almost surely.
\end{proof}

\begin{proof}[Proof of Proposition~\ref{prop:limits} (Special cases and limits)]\leavevmode

  \noindent(i) This case coincides with the distribution function \eqref{eq:llF} at $\beta=0$.

  \noindent(ii) We have that, as $\alpha\to\infty$,
  \begin{equation*}
    \frac{z^{1/\alpha}-1}{L_+^{1/\alpha}-1}\longrightarrow\frac{\log z}{\log L_+}.
  \end{equation*}
  For the raw data, the map is $(\log z-\log m)/\ell_\mu$. Since
  $F_S(S)$ is a uniform random variable on $(0,1)$, $\log\Leh_\mu(S)$ is uniform on
  $(\log m,\log M)$, and the mean of the log-uniform law is
  $(M-m)/\ell_\mu$.

  \noindent(iii) With $\Leh_\rho(y)=ye^{y}$, the map
  $z\mapsto(z-1)e^{z-1}$ increases from $0$ at $z=1$ to
  $\Omega e^{\Omega}=1$ at $z=1+\Omega$. So,
  $F_S(s)=\Leh_\rho(\Leh_\nu(s)-1)$ is a distribution function.

  Next, $Y\eqdef\Leh_\nu(S)-1$ has distribution function $ye^{y}$ and density
  $(1+y)e^{y}$ on $[0,\Omega]$, and $Ye^{Y}=F_S(S)\overset{d}{=}U$, with
  $U$ uniform on $(0,1)$, inverts to
  $Y=W_0(U)$. Integrating $y^{k}$ against $\dd(ye^{y})$ by parts
  gives
  \begin{equation*}
    \E[Y^{k}]=\Omega^{k}-k\int_0^{\Omega}y^{k}e^{y}\dd y,
  \end{equation*}
  which is a polynomial in $\Omega$ and $\Omega^{-1}$, since $e^{\Omega}=\Omega^{-1}$.

  \noindent(iv) Let
  $z\eqdef L_+-v/\lambda$. Then
  \begin{equation*}
    \Prob\bigl(\lambda(L_+-Z)>v\bigr)=C\bigl(G(z)-e^{\beta}\bigr)
    =\frac{G(z)/G(L_+)-e^{\beta}/G(L_+)}{1-e^{\beta}/G(L_+)},
  \end{equation*}
  and
  \begin{equation*}
    \log\frac{G(z)}{G(L_+)}=a\log\Bigl(1-\frac{v}{\lambda L_+}\Bigr)-\frac{\beta v}{\lambda}
    =-v+O\Bigl(\frac{v^{2}}{\lambda L_+}\Bigr),
  \end{equation*}
  since $a\le\lambda L_+$. Also,
  \begin{equation*}
    \frac{e^{\beta}}{G(L_+)}=\exp\{-\beta(L_+-1)-a\log L_+\}
    \le\exp\{-\min(L_+-1,L_+\log L_+)\,\lambda\}\longrightarrow0 .
  \end{equation*}
  Hence,
  \begin{equation*}
    \lambda(L_+-Z)\xrightarrow{d}E\qquad\text{as }\lambda\to\infty,
  \end{equation*}
  where $E\sim\mathrm{Exp}(1)$. By the asymptotic relation \eqref{eq:georate}
  applied to $\nu$,
  \begin{equation*}
    L_+-\Leh_\nu(s)=a_+e^{-r_+s}\bigl(1+\varepsilon(s)\bigr)
  \end{equation*}
  with
  $\varepsilon(s)\to0$ as $s\to\infty$. Since $\Leh_\nu(S)=Z$, we ascertain that
  \begin{equation}\label{eq:gumbelidentity}
    r_+S-\log(a_+\lambda)=-\log\bigl(\lambda(L_+-Z)\bigr)+\log\bigl(1+\varepsilon(S)\bigr).
  \end{equation}
  Since $L_+-Z\xrightarrow{\Prob}0$, we conclude that $S\to\infty$ and
  $\varepsilon(S)\xrightarrow{\Prob}0$. Therefore, the limit law of
  the left-hand side of \eqref{eq:gumbelidentity} is the law of
  $-\log E$, with
  $E\sim\mathrm{Exp}(1)$, which is the standard Gumbel law
  (see Appendix~\ref{app:laws}).

  \noindent(v) A combination of
  representation \eqref{eq:profilecurve} and Theorem~\ref{thm:calculus}(ii),
  yields that
  \begin{equation*}
    \log\Leh_\nu(u/\tau)=K_\mu(u)-K_\mu(u-\tau)-\tau\log m
    =\tau\bigl(K_\mu'(u)-\log m\bigr)+O(\tau^{2})
  \end{equation*}
  uniformly in $u$, because $K_\mu''\le\ell_\mu^{2}/4$. Since
  $\tau\ell_\mu=\log L_+=(L_+-1)(1+O(L_+-1))$, we have
  \begin{equation*}
    \Leh_\nu(u/\tau)=1+(L_+-1)\bigl[F_T(u)+O(\tau)\bigr],
    \qquad F_T=\frac{K_\mu'-\log m}{\ell_\mu}.
  \end{equation*}
  Then
  \begin{equation*}
    F_S(u/\tau)=C\Bigl(G\bigl(1+(L_+-1)[F_T(u)+O(\tau)]\bigr)-e^{\beta}\Bigr)
    \longrightarrow F_T(u)
  \end{equation*}
  uniformly in $u$, because $C(G(1+(L_+-1)p)-e^{\beta})\to p$ uniformly in
  $p\in[0,1]$ as $L_+\downarrow1$, $G$ being a $C^{1}$ function with $G'(1)>0$.

  \noindent(vi) Put
  \begin{equation*}
    H(t)\eqdef\nu\bigl((L_+-t,L_+]\bigr),\qquad 0\le t\le L_+-1.
  \end{equation*}
  For $u>0$, the basic identity \eqref{eq:master} gives
  \begin{equation*}
    L_+-\Leh_\nu(u+1)=\E_{\nu_u}[L_+-X]
    =\frac{\int_0^{L_+-1}t\,(1-t/L_+)^{u}\dd H(t)}{\int_0^{L_+-1}(1-t/L_+)^{u}\dd H(t)} .
  \end{equation*}
  The substitution
  \begin{equation*}
    v=-L_+\log\Bigl(1-\frac{t}{L_+}\Bigr),
    \qquad\text{for which}\qquad
    v=t\bigl(1+O(t)\bigr)\quad\text{as } t\downarrow0,
  \end{equation*}
  turns both integrals into Laplace--Stieltjes
  transforms at the point $u/L_+$ of measures on $[0,\infty)$ whose
  distribution functions are regularly varying at $0$ with indices
  $\kappa+1$ and $\kappa$, respectively, the former being asymptotic to
  $\kappa v/(\kappa+1)$ times the latter as $v\downarrow0$. By Karamata's
  Tauberian theorem (see Bingham, Goldie and
  Teugels~\cite{bingham1987}), the ratio of the two transforms is
  asymptotic to
  \begin{equation*}
    \frac{\kappa}{\kappa+1}\,\frac{\Gamma(\kappa+2)}{\Gamma(\kappa+1)}\,\frac{L_+}{u}
    =\frac{\kappa L_+}{u},\qquad u\to\infty,
  \end{equation*}
  whence
  \begin{equation*}
    L_+-\Leh_\nu(s)\sim\frac{\kappa L_+}{s},\qquad s\to\infty.
  \end{equation*}
  Now, the first
  part of the proof of assertion (iv) does not use the atoms, so that
  \begin{equation*}
    E_\lambda\eqdef\lambda(L_+-Z)\xrightarrow{d}E\sim\mathrm{Exp}(1)
    \qquad\text{as }\lambda\to\infty.
  \end{equation*}
  For $x>0$,
  \begin{equation*}
    \{S>\lambda x\}=\{Z>\Leh_\nu(\lambda x)\}
    =\bigl\{E_\lambda<\lambda\bigl(L_+-\Leh_\nu(\lambda x)\bigr)\bigr\},
  \end{equation*}
  where
  \begin{equation*}
    \lambda\bigl(L_+-\Leh_\nu(\lambda x)\bigr)\longrightarrow\frac{\kappa L_+}{x}
    \qquad\text{as }\lambda\to\infty.
  \end{equation*}
  Since the limit law of $E_\lambda$ is continuous, the convergence of
  the distribution functions of $E_\lambda$ is uniform, and
  \begin{equation*}
    \Prob(S>\lambda x)\longrightarrow1-e^{-\kappa L_+/x}
    \qquad\text{as }\lambda\to\infty,
  \end{equation*}
  which is the assertion.
\end{proof}

\begin{proof}[Proof of Theorem~\ref{thm:shape} (Shape)]\leavevmode

  \noindent(i) It follows from representation
  \eqref{eq:lgdensity} for the density that
  \begin{equation*}
    \psi'(z)=-\frac{(\alpha\beta)^{2}}{(1+\alpha\beta z)^{2}}-\frac{1-\alpha}{\alpha z^{2}} .
  \end{equation*}
  For $\alpha\le1$, all the three terms which emerge on the
  right-hand side of formula \eqref{eq:psi}
  are nonnegative, and both terms, which emerge on the right-hand side
  of the above representation for $\psi'(z)$, are nonpositive,
  for every $\beta\ge0$. Hence, $f_Z$ is nondecreasing and log-concave;
  both properties are strict (i.e., $f_Z$ is strictly increasing and
  strictly log-concave) unless $\alpha=1$ and $\beta=0$, in which case $\psi\equiv0$.

  For $\alpha>1$, the middle term $(1-\alpha)/(\alpha z)$ of $\psi$ equals $1/\alpha-1<0$ at
  $z=1$ and dominates when $\beta$ is small, while for large values of $\beta$
  the rightmost term $\beta$ dominates. The hazard properties
  are the standard ones of log-concave densities on an interval, the
  divergence following from the fact that $G(L_+)-G(z)\to0$. Convexity of $G$ follows
  from the following representation:
  \begin{equation*}
    G''(z)=\bigl[a(a-1)z^{-2}+2a\beta z^{-1}+\beta^{2}\bigr]G(z),
  \end{equation*}
  which is nonnegative for all $z\ge1$ and all values of $\beta\ge0$ if and only
  if $a\ge1$, since at $\beta=0$ it has the sign of $a-1$.

  \noindent(ii)
  The logarithmic derivative of the density \eqref{eq:ll} is as
  follows:
  \begin{equation*}
    (\log f_S)'=\psi(\Leh_\nu)\Leh_\nu'+\frac{\Leh_\nu''}{\Leh_\nu'} .
  \end{equation*}
  At a stationary point, $\psi(\Leh_\nu)\Leh_\nu'\ge0$, since
  $\psi\ge0$ for $\alpha\le1$ and $\Leh_\nu'>0$. Hence, $\Leh_\nu''\le0$.
  We have that the inequality is strict unless $\psi\equiv0$, i.e.,
  unless $\alpha=1$ and $\beta=0$. In the latter case, the density of
  $S$ is proportional to $\Leh_\nu'$, so that the modes of $S$ are the
  inflection points of the curve, at which it turns from convex to
  concave.

  \noindent(iii) If
  $\beta'>\beta$, the ratio $f_Z(z;\alpha,\beta')/f_Z(z;\alpha,\beta)$
  is proportional to
  \begin{equation*}
    \frac{1+\alpha\beta'z}{1+\alpha\beta z}\,e^{(\beta'-\beta)z},
  \end{equation*}
  which is the product of two increasing functions. For $\alpha'<\alpha$, the log-derivative in $z$ of $f_Z(z;\alpha',\beta)/f_Z(z;\alpha,\beta)$
  equals
  \begin{equation*}
    \frac{\alpha-\alpha'}{\alpha\alpha'z}\Bigl[1-\frac{\alpha\alpha'\beta z}{(1+\alpha'\beta z)(1+\alpha\beta z)}\Bigr].
  \end{equation*}
  Evidently, the expression in the square brackets is positive for $\alpha'\le1$, because
  \begin{equation}\label{eq:lralphabracket}
    (1+\alpha'\beta z)(1+\alpha\beta z)-\alpha\alpha'\beta z
    =1+\alpha'\beta z+\alpha\beta z(1-\alpha')+\alpha\alpha'\beta^{2}z^{2}>0 .
  \end{equation}
  In general, the left-hand side of identity
  \eqref{eq:lralphabracket} is the quadratic polynomial
  \begin{equation*}
    q(x)\eqdef\alpha\alpha'x^{2}+bx+1,
    \qquad b\eqdef\alpha+\alpha'-\alpha\alpha',
  \end{equation*}
  evaluated at $x=\beta z\in[\beta,\beta L_+]$. Since $q(0)=1$, the
  polynomial $q$ is nonnegative on $[0,\infty)$ if and only if
  $b\ge-2\sqrt{\alpha\alpha'}$, and
  \begin{equation*}
    b\ge-2\sqrt{\alpha\alpha'}
    \iff\alpha\alpha'\le\bigl(\sqrt\alpha+\sqrt{\alpha'}\bigr)^{2}
    \iff\sqrt{\alpha\alpha'}\le\sqrt\alpha+\sqrt{\alpha'}
    \iff\frac{1}{\sqrt{\alpha'}}+\frac{1}{\sqrt{\alpha}}\ge1 .
  \end{equation*}
  This condition holds whenever
  $\alpha'\le1$ or $\alpha\le4$, which establishes the assertion. If the
  condition fails, then $q$ has two positive roots $x_-<x_+$ and is
  negative exactly on $(x_-,x_+)$. Hence, the likelihood ratio is
  nondecreasing on $[1,L_+]$ if and only if the interval
  $[\beta,\beta L_+]$ does not intersect $(x_-,x_+)$, and it is
  nonincreasing, i.e., the order is reversed, if and only if
  $[\beta,\beta L_+]\subset[x_-,x_+]$. Thus, the condition in assertion
  (iii) is sharp, and the order is reversed for $\beta$ in a window
  bounded away from zero whenever $\alpha'^{-1/2}+\alpha^{-1/2}<1$.

  Both laws
  of $S$ are the images of certain laws on $(1,L_+)$ under the common bijection
  $\Leh_\nu^{-1}$. Hence, the likelihood-ratio order transfers to the
  suddency line, and it also implies the usual stochastic order,
  which implies that the monotonicity of quantiles and means holds.
  In view of Proposition~\ref{prop:limits}(ii), the Jeffreys law of $\nu$
  makes $\log Z$ uniform on $(0,\ell)$. Hence, the likelihood ratio of $S$
  with respect to $S_J$ equals $\ell zf_Z(z)$ at $z=\Leh_\nu(s)$, which
  is
  \begin{equation*}
    \ell C(a+\beta z)z^{a}e^{\beta z}.
  \end{equation*}
  The latter expression is
  increasing in $z$ and hence
  in $s$. Finally, the stochastic order argument gives $\E[S]\ge\E[S_J]=\tfrac12$,
  which is established by applying Theorem~\ref{thm:jeffreys}(iii) to $\nu$.

\end{proof}

\begin{proof}[Proof of Proposition~\ref{prop:modes} (Mode equation and unimodality)]\leavevmode

  \noindent(i) By the density formula \eqref{eq:ll} and the definition
  \eqref{eq:psi} of $\psi$,
  \begin{equation*}
    \bigl(\log f_S(s)\bigr)'=\psi\bigl(\Leh_\nu(s)\bigr)\Leh_\nu'(s)+\frac{\Leh_\nu''(s)}{\Leh_\nu'(s)},
    \qquad s\in\R.
  \end{equation*}
  Since $R'(s)=-\Leh_\nu''(s)/(\Leh_\nu'(s))^{2}$, we get that
  \begin{equation*}
    \bigl(\log f_S(s)\bigr)'=\Leh_\nu'(s)\,D(s),
    \qquad D(s)\eqdef\psi\bigl(\Leh_\nu(s)\bigr)-R'(s),
  \end{equation*}
  and $\Leh_\nu'(s)>0$. Hence, the stationary points of $f_S(s)$ are the
  zeros of $D(s)$, i.e., the solutions of the mode equation
  \eqref{eq:modeequation}. For $\alpha\le1$, $\psi'(z)\le0$ for
  $z\in[1,L_+]$ by the proof of Theorem~\ref{thm:shape}(i), so that
  $\psi(L_+)\le\psi(\Leh_\nu(s))\le\psi(1)$ for every $s\in\R$.

  \noindent(ii) The function $\psi(\Leh_\nu(s))$ is nonincreasing in
  $s$, since $\psi'(z)\le0$ and $\Leh_\nu'(s)>0$, and $R'(s)$ is
  nondecreasing in $s$, since $R(s)$ is convex. Hence, $D(s)$ is
  nonincreasing in $s$. The function $D(s)$ is real-analytic, and it
  does not vanish identically, since otherwise $f_S(s)$ would be
  constant on $\R$. Hence, the zero set of $D(s)$ is discrete, and a
  nonincreasing function with a discrete zero set has at most one zero,
  at which it changes sign from positive to negative. Such a zero
  exists, since otherwise $f_S(s)$ would be monotone on $\R$, which is
  impossible for a positive integrable function. This zero is the
  unique stationary point of $f_S(s)$, and it is the global maximum.

  \noindent(iii) The zeros of $D(s)$ are isolated. Hence, at a local
  minimum $s^{*}$ of $f_S(s)$, the function $D(s)$ is negative for $s$
  immediately to the left of $s^{*}$ and positive for $s$ immediately to
  the right of $s^{*}$, so that $D(s)$ is not nonincreasing on any
  neighbourhood of $s^{*}$. Since $\psi(\Leh_\nu(s))$ is nonincreasing in
  $s$, the function $R'(s)$ is not nondecreasing on any neighbourhood of
  $s^{*}$, so that every neighbourhood of $s^{*}$ contains points $s$ at
  which $R''(s)<0$.

  \noindent(iv) For $\mu=w_m\delta_m+w_M\delta_M$, formula
  \eqref{eq:twoatomcurve} applied to the standardized measure
  $\nu=w_m\delta_1+w_M\delta_{L_+}$ gives
  \begin{equation*}
    \Leh_\nu(s)=1+(L_+-1)\varsigma\bigl(x(s)\bigr),
    \qquad x(s)\eqdef\ell(s-1)+\log\frac{w_M}{w_m}=\ell(s-s_0),
  \end{equation*}
  where $\varsigma$ is the logistic function
  \eqref{eq:logistic}. Hence,
  $\Leh_\nu'(s)=(L_+-1)\ell\,\varsigma'(x(s))$, and
  \begin{equation*}
    R(s)=\frac{1}{(L_+-1)\ell\,\varsigma'(x(s))},
    \qquad
    \frac{1}{\varsigma'(x)}=(1+e^{-x})^{2}e^{x}=2+2\cosh x,
  \end{equation*}
  which yields the stated expression for $R(s)$. Since $\cosh$ is
  convex and $x(s)$ is affine in $s$, the function $R(s)$ is convex in
  $s$. The unimodality follows from assertion (ii).
\end{proof}

\begin{proof}[Proof of Theorem~\ref{thm:tails} (Tail asymptotics and generating function)]\leavevmode

  \noindent(i)--(iii) Write $y_1<\dots<y_k=L_+$ for the distinct standardized atoms,
  with $w_1,\dots,w_k$ denoting their masses. Set $\kappa_i\eqdef\log(L_+/y_i)$, so
  that $0=\kappa_k<\kappa_{k-1}=r_+<\dots$. Then
  \begin{equation*}
    \Leh_\nu(s)=L_+\frac{N(s)}{N(s-1)},
    \qquad\text{where}\qquad
    N(s)\eqdef w_k+\sum_{i<k}w_ie^{-\kappa_is}.
  \end{equation*}
  For a choice of $s>s_1$, the reciprocal $1/N(s-1)$ is a convergent
  geometric series in $(N(s-1)-w_k)/w_k$. Each power is a finite exponential polynomial with exponents belonging to the
  additive semigroup $\Lambda_+$ generated by $\kappa_1,\dots,\kappa_{k-1}$.
  The semigroup is discrete, an element with $n$ summands being
  larger than or equal to $nr_+$. Hence, its elements can be rearranged in increasing order,
  such that
  \begin{equation}\label{eq:curvedirichlet}
    L_+-\Leh_\nu(s)=\sum_{j\ge1}a_je^{-\kappa^{(j)}s},
    \qquad s\ge s_1.
  \end{equation}
  The latter series is absolutely convergent, with exponents $\kappa^{(1)}<\kappa^{(2)}<\dots$
  in $\Lambda_+$, and
  \begin{equation*}
    a_1=L_+\frac{w_{k-1}}{w_k}\bigl(e^{r_+}-1\bigr).
  \end{equation*}

  Since $G$ is analytic at $L_+$ and
  $\delta(s)\eqdef L_+-\Leh_\nu(s)\to0$, we ascertain that
  \begin{equation*}
    1-F_S(s)=C\bigl(G(L_+)-G(L_+-\delta(s))\bigr)
    =\sum_{j\ge1}(-1)^{j+1}\frac{CG^{(j)}(L_+)}{j!}\delta(s)^{j}
  \end{equation*}
  converges for sufficiently large values of $s$. In addition, all the powers of the series
  which emerges in \eqref{eq:curvedirichlet} are again absolutely
  convergent series of exponentials with exponents in $\Lambda_+$,
  since $\Lambda_+$ is closed under addition. Rearranging, for
  $s$ beyond some $s_2$, we get that
  \begin{equation}\label{eq:taildirichlet}
    1-F_S(s)=\sum_{j\ge1}c_je^{-\kappa^{(j)}s},
  \end{equation}
  where the leading coefficient is $c_1=CG'(L_+)a_1=c_+$.

  Hence, for $s\ge s_2$, the survival function is a convergent
  series of exponentials with rates belonging to the discrete
  semigroup $\Lambda_+$. Its
  leading rate is $r_+=\kappa^{(1)}$. Relation \eqref{eq:taildirichlet}
  is the first of the tail relations \eqref{eq:tails} of assertion (i) with
  $\delta_+=\kappa^{(2)}-\kappa^{(1)}$. Since the second smallest element
  of $\Lambda_+$ is $\min(2\kappa_{k-1},\kappa_{k-2})$, we have that
  \begin{equation*}
    \delta_+=\min(r_+,\kappa_{k-2}-\kappa_{k-1}),
  \end{equation*}
  which is the smaller of
  the leading rate and the next logarithmic gap. In particular,
  $\delta_+=r_+$ when there are two atoms only. Term-by-term differentiation
  gives the validity of
  \begin{equation*}
    f_S(s)\sim r_+c_+e^{-r_+s},\qquad s\to\infty,
  \end{equation*}
  and the hazard limit of assertion (ii). The
  quantile statement (iii) simply inverts the tail relation \eqref{eq:tails}.

  The lower tail admits the same
  evaluation at the other end, where
  \begin{equation*}
    \Leh_\nu(s)-1\sim\frac{w_{m'}}{w_m}\bigl(1-e^{-r_-}\bigr)e^{r_-s},
    \qquad s\to-\infty,
  \end{equation*}
  and the expansion is in terms of the exponentials
  $e^{s\log y_i}=y_i^{\,s}$, whose rates $\log y_i$ belong to the
  additive semigroup generated by $\log y_2,\dots,\log y_k$, so
  that
  \begin{equation*}
    \delta_-=\min\bigl(r_-,\log(y_3/y_2)\bigr)
    \qquad\text{when } k\ge3.
  \end{equation*}

  \noindent(iv) The finiteness of $M_S$ on $(-r_-,r_+)$ and its divergence outside this
  interval easily follow from the tail relations \eqref{eq:tails} and \eqref{eq:tails2}. For $-r_-<t<r_+$, integration by
  parts gives
  \begin{equation}\label{eq:mgfparts}
    M_S(t)=1+t\int_0^{\infty}e^{ts}\bigl(1-F_S(s)\bigr)\dd s
    -t\int_{-\infty}^{0}e^{ts}F_S(s)\dd s .
  \end{equation}
  Inserting expansion \eqref{eq:taildirichlet} into the first
  integral in \eqref{eq:mgfparts} over the range $s\ge s_2$, we get
  \begin{equation*}
    t\int_{s_2}^{\infty}e^{ts}\bigl(1-F_S(s)\bigr)\dd s
    =t\sum_{j\ge1}c_j\frac{e^{(t-\kappa^{(j)})s_2}}{\kappa^{(j)}-t},
  \end{equation*}
  with the interchange of summation and integration justified by
  the following bound:
  \begin{equation*}
    \sum_j|c_j|\int_{s_2}^\infty e^{(t-\kappa^{(j)})s}\dd s
    \le\frac{e^{ts_2}}{r_+-t}\sum_j|c_j|e^{-\kappa^{(j)}s_2}<\infty .
  \end{equation*}
  Note that the $j=1$ term is as follows:
  \begin{equation*}
    \frac{r_+c_+}{r_+-t}+O(1)\qquad\text{as } t\uparrow r_+,
  \end{equation*}
  and the
  rest stays bounded. This is the first of the Abelian relations
  \eqref{eq:abelian}. The second relationship is established by following
  along the same lines. The steepness follows from the fact that
  \begin{equation*}
    M_S'(t)=\frac{r_+c_+}{(r_+-t)^{2}}+O\bigl((r_+-t)^{-1}\bigr),
  \end{equation*}
  and its combination with the
  Abelian relationship stipulates that
  \begin{equation*}
    K_S'(t)=\frac{M_S'(t)}{M_S(t)}\sim\frac{1}{r_+-t}\longrightarrow\infty
    \qquad\text{as } t\uparrow r_+,
  \end{equation*}
  and symmetrically at $-r_-$.

\end{proof}

\begin{proof}[Proof of Theorem~\ref{thm:moments} (Moments and entropy)]\leavevmode

  \noindent(i) Since $f_Z=CG'$, integration by parts gives that, for complex $w$,
  \begin{equation*}
    \E[Z^{w}]=C\bigl[z^{w}G\bigr]_1^{L_+}-wC\int_1^{L_+}z^{w-1}G(z)\dd z.
  \end{equation*}
  Evidently, $z^{w-1}G(z)=z^{w+a-1}e^{\beta z}$, which is the integrand of
  $M_\beta(w+a)$, is an entire function of $w$. The same computation with $e^{tz}$
  gives the validity of formula \eqref{eq:lgmgf}, since the integrand $e^{tz}G(z)=z^{a}e^{(\beta+t)z}$
  is that of $M_{\beta+t}(a+1)$.

  \noindent(ii) The proof is straightforward. Namely,
  \begin{equation*}
    \E[Z^{k}]=C\int_1^{L_+}z^{k}G'(z)\dd z
    =C\bigl[aM_\beta(k+a)+\beta M_\beta(k+a+1)\bigr].
  \end{equation*}
  Equating the above expression with $H_k-kCM_\beta(k+a)$, which emerges from (i), ascertains the
  validity of the following recurrence relationship:
  \begin{equation}\label{eq:Mrec}
    \beta M_\beta(k+a+1)=\bigl(L_+^{k}G(L_+)-e^{\beta}\bigr)-(k+a)M_\beta(k+a),
  \end{equation}
  whose case $k=0$ is the normalization
  $1=C[aM_\beta(a)+\beta M_\beta(a+1)]$. Eliminating $M_\beta(1+a)$
  from $m_1=H_1-CM_\beta(1+a)$ implies the validity of formula \eqref{eq:m1}. For $k\ge2$, (i)
  implies that $CM_\beta(k-1+a)=(H_{k-1}-m_{k-1})/(k-1)$, and an
  application of recurrence \eqref{eq:Mrec}
  at $k-1$ implies that
  \begin{equation*}
    CM_\beta(k+a)=\frac1\beta\bigl[H_{k-1}-(k-1+a)CM_\beta(k-1+a)\bigr].
  \end{equation*}
  Substituting into $m_k=H_k-kCM_\beta(k+a)$ yields the validity of
  recurrence \eqref{eq:momentrec}.

  \noindent(iii) First, $h(Z)=-\E\log f_Z(Z)$ is
  read off the density \eqref{eq:lgdensity}. By the density
  formula \eqref{eq:ll},
  \begin{equation*}
    h(S)=-\E\log f_Z(Z)-\E\log\Leh_\nu'(S),
  \end{equation*}
  with
  $\Leh_\nu'(s)=\Cov_{\nu_{s-1}}(X,\log X)$.
\end{proof}

\begin{proof}[Proof of Theorem~\ref{thm:jeffreys} (Jeffreys law)]\leavevmode

  \noindent(i) The distribution function of the Jeffreys law is as follows:
  \begin{equation*}
    F_S=\frac{\Lambda_\mu-\log m}{\ell_\mu},\qquad\text{so that}\qquad f_S=\frac{\Lambda_\mu'}{\ell_\mu}.
  \end{equation*}
  Now, recall that, in view of the Jeffreys identity of Theorem~\ref{thm:master},
  \begin{equation*}
    \Lambda_\mu'(s)=J(\mu_{s-1},\mu_s)=\int_{s-1}^{s}I(u)\dd u,
  \end{equation*}
  which,
  together with $f_S=\Lambda_\mu'/\ell_\mu$, gives the density
  \eqref{eq:jeffreysdensity}. Recall that $K_\mu'$ increases from $\log m$ to
  $\log M$ by the proof of Theorem~\ref{thm:statgen}(i). Since $I=K_\mu''$, this yields
  that $\int_\R I(u)\dd u=\ell_\mu$.

  \noindent(ii) Recall that the distribution function $F_T$ increases from $0$ to
  $1$ with density $I/\ell_\mu$, and that
  \begin{equation*}
    f_S(s)=\int_{s-1}^{s}f_T(u)\dd u=\bigl(f_T*\mathbf 1_{[0,1]}\bigr)(s)
  \end{equation*}
  is the density of $T+U$. Differentiating $F_S(s)=\int_{s-1}^{s}F_T(u)\dd u$
  with respect to $s$ implies that
  \begin{equation*}
    f_S(s)=F_T(s)-F_T(s-1)\le1
    \quad\text{and}\quad
    f_S'(s)=\frac{I(s)-I(s-1)}{\ell_\mu}.
  \end{equation*}
  Since the cumulants of the sum of independent random variables
  possess the additivity property, and the cumulant function of $U$ is
  \begin{equation*}
    \log\frac{e^{t}-1}{t}=\sum_{j\ge1}\frac{B_j}{j}\frac{t^{j}}{j!},
  \end{equation*}
  where $B_j$ are the Bernoulli numbers, we get that
  $\kappa_j(S)=\kappa_j(T)+B_j/j$. Recall that
  the characteristic function of $U$ is $(e^{it}-1)/(it)$, which
  vanishes at $t=2\pi j$, $j\ne0$, and so does the product
  $\E[e^{itT}]\,\E[e^{itU}]$, which is the characteristic function of $S$.
  It is known that the characteristic function of an infinitely divisible law has no
  real zeros (see, e.g., Steutel and van Harn~\cite{steutel2004}). Hence, $S$ is
  not infinitely divisible, since the opposite assumption would lead to a
  contradiction.

  \noindent(iii) We have that
  \begin{equation*}
    \E[T^{+}]=\int_0^\infty\bigl(1-F_T(u)\bigr)\dd u
    =\frac1{\ell_\mu}\Bigl[K_\mu(0)-\lim_{u\to\infty}\bigl(K_\mu(u)-u\log M\bigr)\Bigr],
  \end{equation*}
  and $Z_\mu(u)M^{-u}=\int(x/M)^{u}\dd\mu\to w_M$ by dominated
  convergence. Therefore,
  \begin{equation*}
    \E[T^{+}]=\frac{\log\mu(\Rpos)-\log w_M}{\ell_\mu}=-\frac{\log p_{\max}}{\ell_\mu}.
  \end{equation*}
  Similarly, $\E[T^{-}]$ can be evaluated along the same lines at $-\infty$, and
  $\E[S]=\E[T]+\tfrac12$ by (ii). For a sample with distinct extremes,
  $p_{\min}=p_{\max}=1/n$.

  For the two-point measure $\mu=\delta_m+\delta_M$, the escort $\mu_u$ is a
  Bernoulli law that assigns the probability $\varsigma(\ell_\mu u)$ to
  $M$ and the complementary probability to $m$. Hence,
  $F_T(u)=\varsigma(\ell_\mu u)$ is logistic with scale $1/\ell_\mu$.

  \noindent(iv) In the atomic case, the asymptotic relation
  \eqref{eq:georate} states that $M-\Leh_\mu(s)$ decays exponentially
  with rate $\log(M/M')$. Since the map
  \begin{equation}\label{eq:jeffreysmap}
    \Phi(z)=\frac{\log z-\log m}{\ell_\mu},\qquad m\le z\le M,
  \end{equation}
  which produces $F_S=\Phi(\Leh_\mu)$ from $\Leh_\mu$,
  has a positive derivative at the upper extreme $M$, the same rate
  holds for $1-F_S(s)=\Phi(M)-\Phi(\Leh_\mu(s))$.

  For a continuous case, write
  $M-\Leh_\mu(s)=\E_{\mu_{s-1}}[M-X]$. Under $\mu_u$, the density of
  $M-X$ in the neighbourhood of $0$ is proportional to
  \begin{equation*}
    \Bigl(1-\frac tM\Bigr)^{u}t^{k}\sim e^{-ut/M}t^{k},\qquad u\to\infty,
  \end{equation*}
  and a subsequent application of Watson's lemma implies that,
  as $u\to\infty$,
  \begin{equation*}
    \E_{\mu_u}[M-X]\sim\frac{(k+1)M}{u},
  \end{equation*}
  since the contribution of $\{x\le M-\varepsilon\}$ is exponentially
  smaller. Hence, as $s\to\infty$,
  \begin{equation}\label{eq:contacttail}
    1-F_S(s)=\Phi(M)-\Phi(\Leh_\mu(s))\sim\Phi'(M)\,\frac{(k+1)M}{s}
  \end{equation}
  for any map $\Phi$ with a continuous positive derivative at $M$,
  applied to the raw Lehmer curve $\Leh_\mu$. For the Jeffreys law, the
  map is \eqref{eq:jeffreysmap}, so that $\Phi'(M)=1/(M\ell_\mu)$,
  and the right-hand side of \eqref{eq:contacttail} becomes
  $(k+1)/(\ell_\mu s)$, which coincides with relation \eqref{eq:cauchytail}.

  For a
  generic member of the family, the same relation is applied to the
  standardized curve $\Leh_\nu$, with $L_+$ in place of $M$ and with
  the map $\Phi(z)=C(G(z)-e^{\beta})$, $1\le z\le L_+$, whose derivative at $L_+$
  equals $f_Z(L_+)$. In this case, since the power map preserves the order of
  contact $k$, the right-hand side of \eqref{eq:contacttail} becomes
  $f_Z(L_+)L_+(k+1)/s$.

  \noindent(v) The mirror statements at $m$ can be established by the
  same computation. We start with
  \begin{equation*}
    \Leh_\mu(s)-m=\E_{\mu_{s-1}}[X-m].
  \end{equation*}
  Since the
  density of $X-m$ in the neighbourhood of $0$ is proportional to
  $(1+t/m)^{u}t^{k'}\sim e^{ut/m}t^{k'}$ as $u\to-\infty$, we get that
  \begin{equation*}
    \E_{\mu_u}[X-m]\sim\frac{(k'+1)m}{|u|},\qquad u\to-\infty.
  \end{equation*}
  For the standardized curve, the
  lower extreme $m$ is replaced by $1$, and the derivative of
  $\Phi(z)=C(G(z)-e^{\beta})$ at $z=1$ equals $f_Z(1)$, which gives
  $f_Z(1)(k'+1)/s$.
\end{proof}

\begin{proof}[Proof of Theorem~\ref{thm:limits} (Limit theorems)]\leavevmode

  \noindent(i) The exponential tails of Theorem~\ref{thm:tails} guarantee
  the finiteness of all
  the moments and the fulfillment of the central limit theorem. Also, the
  fact that
  \begin{equation*}
    n\Bigl(1-F_S\Bigl(\frac{x+\log(nc_+)}{r_+}\Bigr)\Bigr)\longrightarrow e^{-x},
    \qquad x\in\R,
  \end{equation*}
  stipulates that the normalized sample maximum converges in law to
  $-\log E$, which has the standard Gumbel
  distribution.

  Cram\'er's theorem, in the form established in Dembo and
  Zeitouni~\cite{dembo1998}, Theorem 2.2.3, gives the large
  deviation principle with the rate function being the Legendre transform $I_S$ of
  $K_S$. Since $K_S$ is finite, differentiable and strictly convex
  on $(-r_-,r_+)$ and steep by Theorem~\ref{thm:tails}(iv), its
  derivative $K_S'$ maps $(-r_-,r_+)$ onto $\R$. A subsequent
  application of part (c) of
  Lemma 2.2.5 of Dembo and Zeitouni~\cite{dembo1998} gives that
  \begin{equation*}
    I_S(y)=\eta y-K_S(\eta)\qquad\text{for } y=K_S'(\eta),
  \end{equation*}
  and hence, $I_S$ is finite
  on $\R$. Also, Dembo and
  Zeitouni~\cite{dembo1998} ascertain (see Section~2.2 therein) that $I_S$ is strictly convex and
  infinitely differentiable on the interior of the range of $K_S'$,
  which is $\R$. Since $0$ is an interior point of $(-r_-,r_+)$, Lemma
  2.2.20 of Dembo and Zeitouni~\cite{dembo1998} gives, in addition,
  that $I_S$ is a good rate function, that is, a rate function whose
  level sets are compact.

  \noindent(ii) It is well known that each probability law with the tails of order $d_\pm/s$ belongs to the
  domain of attraction of a stable law with index one, with the norming
  $a_n=n$ and centering $b_n=\E[S;|S|\le n]$, by the classical
  criterion of regular variation and tail balance, see
  Feller~\cite{feller1971}, Section XVII.5, or
  Zolotarev~\cite{zolotarev1986}. The norming is
  $a_n=n$ rather than $n(d_++d_-)$ because the slowly varying factor
  of the tails is a constant, and the constants $d_\pm$ are then
  carried by the L\'evy measure of the limit; in the borderline case
  of index two with the tails of order $d_\pm/s^2$, which is treated,
  among others, in Section 2.2 of Vinogradov~\cite{vinogradov1994}, the constants
  $d_\pm$ are instead absorbed by the norming of the normal limit,
  which is of the order $(n\log n)^{1/2}$ since the truncated second
  moment of $S$ grows logarithmically.

  The L\'evy measure $\Pi$ of the
  present limit has the following density:
  \begin{equation*}
    \frac{d_+}{x^{2}}\quad\text{on }(0,\infty)\qquad\text{and}\qquad \frac{d_-}{|x|^{2}}\quad\text{on }(-\infty,0).
  \end{equation*}
  The characteristic exponent of the limit is
  \begin{equation*}
    \int_{\R}\bigl(e^{itx}-1-itx\mathbf 1_{|x|\le1}\bigr)\dd\Pi(x)+i\gamma't,
  \end{equation*}
  where the linear term $i\gamma't$ is determined by the centering.
  The substitution $y=|t|x$ gives
  \begin{equation*}
    \int_0^\infty\frac{e^{itx}-1-itx\mathbf 1_{x\le1}}{x^{2}}\dd x
    =-\frac\pi2|t|-it\log|t|+i(1-\gamma_E)\,t,
  \end{equation*}
  with $\gamma_E$ being Euler's constant, since
  \begin{equation*}
    \int_0^\infty\frac{\cos y-1}{y^{2}}\dd y=-\frac\pi2,
  \end{equation*}
  and
  \begin{equation*}
    \int_0^\infty\frac{\sin y-y\mathbf 1_{y\le|t|}}{y^{2}}\dd y
    =\int_0^\infty\frac{\sin y-y\mathbf 1_{y\le1}}{y^{2}}\dd y-\log|t| .
  \end{equation*}
  The negative half-line contributes the conjugate expression with
  $d_-$ in place of $d_+$ and $-t$ in place of $t$, and the sum is
  the exponent of the characteristic function \eqref{eq:stable1},
  the linear terms being absorbed into $\gamma$.

  In the form given by formula
  \eqref{eq:stableA} of Appendix~\ref{app:laws}, a stable law of index one has the
  characteristic function
  with scale $\lambda_{\mathrm A}>0$, skewness
  $\beta_{\mathrm A}\in[-1,1]$ and location $\gamma_{\mathrm A}$,
  and a subsequent reading of the exponent of \eqref{eq:stable1} in this form stipulates that
  \begin{equation*}
    \lambda_{\mathrm A}=\frac\pi2\bigl(d_++d_-\bigr)\quad\text{and}\quad \beta_{\mathrm A}=\frac{d_+-d_-}{d_++d_-}.
  \end{equation*}

  Integration of $\int_0^n s\dd F_S(s)$ by parts shows that, as
  $n\to\infty$,
  \begin{equation*}
    \E[S;|S|\le n]=(d_+-d_-)\log n+O(1),
  \end{equation*}
  and the centering itself stays bounded when $d_+=d_-$. In this special case, the
  exponent \eqref{eq:stable1} is symmetric and reduces to
  \begin{equation*}
    -\pi d_+|t|+i\gamma t,
  \end{equation*}
  which corresponds to a Cauchy law with scale $\pi d_+$, which is $\pi(k+1)/\ell_\mu$
  for the Jeffreys law with $k_\pm=k$. It remains to note that the limit law of the maximum
  is derived from the fact that
  \begin{equation*}
    n\bigl(1-F_S(nx)\bigr)\longrightarrow\frac{d_+}{x},\qquad x>0,
  \end{equation*}
  which is the extreme-value criterion of Resnick~\cite{resnick2007},
  where the limit $\exp(-d_+/x)$ corresponds to the Fr\'echet law of index one and
  scale $d_+$.
\end{proof}

\section{Review of standard probability laws}\label{app:laws}

For the reader's convenience, we collect here the standard
probability laws that appear in the paper. Throughout, $f_X$ and $F_X$ denote the
density and the distribution function of a random variable $X$,
respectively. Also, $\varsigma$ denotes the logistic function
\begin{equation}\label{eq:logistic}
  \varsigma(x)\eqdef\frac{1}{1+e^{-x}},\qquad x\in\R,
\end{equation}
whose inverse is the logit
\begin{equation}\label{eq:logitdef}
  \logit(p)\eqdef\log\frac{p}{1-p},\qquad 0<p<1.
\end{equation}

\begin{description}[leftmargin=0pt,style=unboxed,font=\normalfont\itshape,itemsep=2pt]
\item[Standard Gumbel law.]
  \begin{equation*}
    X\sim\mathrm{Gumbel}:\ F_X(x)=\exp\bigl(-e^{-x}\bigr),
    \qquad x\in\R.
  \end{equation*}
  Also, if $E\sim\mathrm{Exp}(1)$, the exponential law with
  mean one, then
  $-\log E\sim\mathrm{Gumbel}$.
\item[Fr\'echet law with index one and scale $c>0$.]
  \begin{equation*}
    X\sim\mathrm{Fr\acute echet}(1,c):\ F_X(x)=\exp(-c/x),\qquad x>0.
  \end{equation*}
\item[Logistic law with location $a\in\R$ and scale $b>0$.]
  \begin{equation*}
    X\sim\mathrm{Logistic}(a,b):\ F_X(x)=\varsigma\Bigl(\frac{x-a}{b}\Bigr),
    \qquad x\in\R,
  \end{equation*}
  so that
  \begin{equation*}
    f_X(x)=\frac1b\,\varsigma'\Bigl(\frac{x-a}{b}\Bigr),\qquad x\in\R.
  \end{equation*}
\item[Cauchy law with location $\gamma\in\R$ and scale $c>0$.]
  \begin{equation*}
    X\sim\mathrm{Cauchy}(\gamma,c):\ f_X(x)=\frac{c}{\pi\bigl(c^{2}+(x-\gamma)^{2}\bigr)},\qquad x\in\R,
  \end{equation*}
  whose characteristic function is
  \begin{equation*}
    \E\bigl[e^{itX}\bigr]=\exp\bigl(-c|t|+i\gamma t\bigr),\qquad t\in\R.
  \end{equation*}
\item[Stable law with index one.]
  It is the law whose characteristic function is
  \begin{equation}\label{eq:stableA}
    \E\bigl[e^{itX}\bigr]=\exp\Bigl\{\lambda_{\mathrm A}\Bigl(i\gamma_{\mathrm A} t-|t|-i\frac{2}{\pi}\beta_{\mathrm A}\,t\log|t|\Bigr)\Bigr\},
    \qquad t\in\R,
  \end{equation}
  with scale $\lambda_{\mathrm A}>0$, skewness
  $\beta_{\mathrm A}\in[-1,1]$ and location $\gamma_{\mathrm A}\in\R$,
  in the parametrization (A) of Zolotarev~\cite{zolotarev1986}.
  The Cauchy law is its symmetric member, which corresponds to
  $\beta_{\mathrm A}=0$.
\end{description}

\end{document}